\documentclass[11pt,a4paper]{article}
\usepackage[margin=1in]{geometry}
\usepackage{iftex}
\ifPDFTeX
  \usepackage[T1]{fontenc}
  \usepackage[utf8]{inputenc}
  \usepackage{lmodern}
\else
  \usepackage{fontspec}
\fi
\usepackage{amsmath,amsthm,amssymb,mathtools,enumitem,booktabs}
\usepackage{xcolor,tikz}
\usetikzlibrary{arrows.meta,positioning,calc,decorations.pathreplacing,backgrounds}
\usepackage[hidelinks,bookmarksnumbered=false,
 pdftitle={The Bermond--Thomassen conjecture for sufficiently large k},
 pdfauthor={Jiangdong Ai and Xiangjie Yi}]{hyperref}
\newtheorem{theorem}{Theorem}[section]
\newtheorem{lemma}[theorem]{Lemma}
\newtheorem{proposition}[theorem]{Proposition}
\newtheorem{conjecture}[theorem]{Conjecture}
\theoremstyle{definition}
\newtheorem{definition}[theorem]{Definition}
\allowdisplaybreaks[1]
\title{The Bermond--Thomassen conjecture for sufficiently large $k$}
\author{Jiangdong Ai\thanks{\raggedright School of Mathematical Sciences and LPMC, Nankai University,
Tianjin 300071, China. Email: \texttt{jd@nankai.edu.cn}.
Supported by the National Natural Science Foundation of China (Nos.~12522117 and 12401456),
the Fundamental and Interdisciplinary Disciplines Breakthrough Plan of the Ministry of Education
of China (No.~JYB2025XDXM207), and the Fundamental Research Funds for the Central Universities,
Nankai University.}
\and Xiangjie Yi\thanks{\raggedright School of Mathematical Sciences and LPMC, Nankai University,
Tianjin 300071, China. Email: \texttt{2310184@mail.nankai.edu.cn}.}}
\date{}
\begin{document}
\maketitle
\begin{abstract}
Let $f(k)$ be the least integer $d$ such that every digraph with minimum out-degree at
least $d$ contains $k$ vertex-disjoint directed cycles. We prove that $f(k)=2k-1$ for every
$k\ge10^{9000}$. This gives an independent proof of the Bermond--Thomassen conjecture
for all sufficiently large $k$, first proved by Frederic Folz.
We also prove that every digraph with minimum out-degree $d\ge1$ has a fractional packing
of directed cycles of total weight at least $(d+1)/2$, which is best possible. Our proof uses a
quantitative form of this fractional bound, a potential function on the out-neighbourhoods
that controls the successive deletion of cycles, and an exchange argument for systems of
vertex-disjoint paths.

\smallskip\noindent\textbf{Keywords:} Bermond--Thomassen conjecture, directed cycles,
vertex-disjoint cycles, minimum out-degree, fractional packing.

\smallskip\noindent\textbf{2020 Mathematics Subject Classification:} 05C20, 05C38, 05C35, 05C70.
\end{abstract}

\section{Introduction}\label{s1}

All digraphs in this paper are finite and have no loops and no parallel arcs.
Two opposite arcs between the same pair of vertices are allowed, and they form a directed cycle
of length two. Paths and cycles are always directed, and two subdigraphs are disjoint if
they have no common vertex. For a nonempty digraph $G$, let $\delta^+(G)$ denote its
minimum out-degree and let $\nu(G)$ denote the maximum number of pairwise disjoint
cycles in $G$. For a positive integer $k$, let $f(k)$ be the least integer $d$ such that every
digraph $G$ with $\delta^+(G)\ge d$ satisfies $\nu(G)\ge k$.

Thomassen~\cite{Thomassen} proved that $f(k)$ is finite for every $k$. The complete
symmetric digraph on $2k-1$ vertices has minimum out-degree $2k-2$ and does not contain
$k$ disjoint cycles, so $f(k)\ge2k-1$. In 1981 Bermond and Thomassen~\cite{BT}
conjectured that this lower bound is sharp.

\begin{conjecture}\label{C1.1}
For every positive integer $k$, we have $f(k)=2k-1$.
\end{conjecture}

Conjecture~\ref{C1.1} is known as the Bermond--Thomassen conjecture.
The case $k=1$ is trivial and the case $k=2$ was proved by Thomassen~\cite{Thomassen}.
Lichiardopol, P\'or and Sereni~\cite{LPS} proved the case $k=3$, and a shorter proof
was later given by Bai and Manoussakis~\cite{BM}. Bang-Jensen, Bessy and
Thomass\'e~\cite{BBT} proved the conjecture for tournaments. For general digraphs,
Alon~\cite{Alon} proved the first linear bound $f(k)\le64k$, and Buci\'c~\cite{Bucic}
improved it to $f(k)\le18k$. Very recently, Bang-Jensen, G.~Wang and Y.~Wang~\cite{BWW}
proved that
\[
 f(k)\le2k+O\bigl(k^{3/4}\sqrt{\log k}\bigr),
\]
so the conjecture holds asymptotically. Bessy, Muis, Sereni, Steiner and
Wiederrecht~\cite{BMSSW} proved a relaxation in which each of the $k$ disjoint
cycles may have at most one arc directed against the cyclic order.

Folz~\cite[Theorem~1.1]{Folz} proved the Bermond--Thomassen conjecture for all
sufficiently large $k$. His preprint appeared on GitHub on 12 December 2026,
before we submitted the first version of this paper to arXiv on 22 December 2026.
We acknowledge Folz's priority for this result. We obtained the result independently
and were unaware of his GitHub preprint when we submitted our first version.
Our proof gives the following explicit threshold.

\begin{theorem}\label{Th1.2}
For every integer $k\ge10^{9000}$, every digraph $G$ with $\delta^+(G)\ge2k-1$
contains $k$ disjoint cycles. Consequently, $f(k)=2k-1$ for every $k\ge10^{9000}$.
\end{theorem}

We have made no attempt to optimise the bound on $k$. Appendix~\ref{app}
verifies the parameter inequalities in Lemma~\ref{L5.1} for this choice of threshold.

The first step of our proof concerns the fractional version of the problem.
A fractional cycle packing of a digraph $G$ assigns a nonnegative weight to every
cycle of $G$ in such a way that, for every vertex $v$, the total weight of the cycles
through $v$ is at most one. Let $\nu^*(G)$ denote the maximum total weight of a fractional
cycle packing of $G$. Bang-Jensen, Wang and Wang~\cite[Theorem~5.2]{BWW} proved that
$\nu^*(G)\ge\delta^+(G)/2$. We prove the following sharp bound.

\begin{theorem}\label{Th1.3}
Every digraph $G$ with minimum out-degree $d\ge1$ satisfies $\nu^*(G)\ge(d+1)/2$.
\end{theorem}

Since every cycle has at least two vertices, every digraph on $d+1$ vertices satisfies
$\nu^*\le(d+1)/2$, so Theorem~\ref{Th1.3} is best possible for the complete symmetric
digraph on $d+1$ vertices. For $d=2k-1$, Theorem~\ref{Th1.3} supplies fractional
weight $k$. The difficulty in Theorem~\ref{Th1.2} is to convert this weight into $k$
integral cycles without any loss.

\subsection{Outline of the proof}

Let $d=2k-1$, suppose that Theorem~\ref{Th1.2} fails for $k$, and let $G$ be a
counterexample of minimum order. A contraction argument that goes back to
Thomassen~\cite{Thomassen} and Alon~\cite{Alon} shows that $G$ has at most $d^3$
vertices, and by deleting surplus arcs we may assume that all out-degrees equal $d$. We call the
out-neighbourhood of a vertex its \emph{row}. A probability distribution on the rows
assigns to every vertex $v$ a price $z_v$, namely the probability that a random row
contains $v$. The proof has three parts.

\smallskip
\noindent\textbf{An additive bound.}
By linear programming duality, Theorem~\ref{Th1.3} says that if $\delta^+(D)\ge r\ge1$
and $z$ is a nonnegative weight function on $V(D)$ such that $z(C)\ge2$ for every cycle
$C$ of $D$, then the total weight $|z|$ is at least $r+1$. For weights in $[0,1]$,
Section~\ref{s4} also gives
\[
 |z|-r\ge \frac1{2000}\sum_v z_v(1-z_v).
\]
This additional estimate is useful when many prices are far from zero and one.

In Section~\ref{s6} we consider probability distributions $\pi$ on the rows. Their
prices lie in $[0,1]$, but they need not satisfy the cycle constraints. We minimise
the total price minus a concave regularising term over all distributions. This term
involves $\sum_i\pi_i^{1-1/L}$ and a measure of the variation between rows,
where $L=10\log(2d)$. The resulting potential
$F(S)$, defined for every nonempty set $S$ of remaining vertices, differs from the size
$r(S)$ of a smallest row in $S$ by $O(\log^3d)$. All rows are kept throughout,
including those of deleted vertices. Only the deleted vertices are removed from the rows.
When $r(S)\ge2T$, where $T=O(\log^2d)$, a sampling argument
(Lemma~\ref{L6.4}) gives a cycle whose deletion decreases the potential by less than
$2+4T/r(S)$. Induction on $|S|$ then gives $\delta^+(D)\le2\nu(D)+O(\log^3d)$
for every nonempty digraph $D$ with at most $d^3$ vertices
(Proposition~\ref{P6.5}).

\smallskip
\noindent\textbf{A set of about $2k-1$ roots.}
In Sections~\ref{s7} and~\ref{s8} we delete cycles from $G$ as long as the potential
decreases by less than two with a fixed margin and the cycle has small intersections
with all ordered differences of rows. In $G$ the sampling argument gives both
properties whenever $r(S)\ge2T$ and $\sum_{v\in S}z_v(1-z_v)\ge R/100$.
The additive bound prevents the smallest row size from dropping below $0.99d$.
When the process stops, almost all prices are therefore close to zero or one.
The vertices of price at least $1/2$ form a first set of roots. If $J$ cycles
have been deleted, there are about $d-2J$ such roots, and we find about $2J$
further roots on the deleted cycles.

To do so we compare two rows chosen only after all deletions have been made.
A single inequality for the largest loss over the rows being compared bounds
all the losses simultaneously. We obtain $d+O(\log^5d)$ roots and a system of
disjoint paths starting at the roots whose last vertices send arcs to almost all
roots. Two paths whose last vertices send arcs to each other's roots close to a
cycle, so a matching of such pairs gives disjoint cycles.

\smallskip
\noindent\textbf{The exact bound.}
In Sections~\ref{s9}--\ref{s11} we replace this system by twelve sparser systems
of paths and enlarge the set of roots by a small number of separating vertices.
Each path system gives one colour. After excluding a small set of roots we prove
the following property (Lemma~\ref{L11.3}). Suppose that a nonroot vertex can
be reached from two distinct remaining roots by paths containing no further root
and using at most four colours in total. From this vertex one can reach,
by steps to uncoloured nonroot vertices, a vertex whose out-neighbours consist
of all roots except the two initial roots and a fixed set of reserved roots,
together with exactly two nonroot vertices.

Sections~\ref{s12} and~\ref{s13} use this property to produce a local configuration
of cycles and paths on at most three roots that gains one unit in the count.
Such configurations can occur only near a small set of roots. We obtain a contradiction
by choosing a root whose forward neighbourhood of radius three avoids this set.
The last step uses Thomassen's theorem that $f(2)=3$.

\smallskip
\noindent\textbf{Relation to earlier work.}
Our argument shares with the work of Bang-Jensen, Wang and Wang~\cite{BWW} the use of
fractional cycle packings and successive deletion of cycles. They sample a cycle from
a fractional packing in a randomly chosen colour class and control inverse powers of
the remaining out-degrees~\cite[Sections~5 and~6]{BWW}. We prove the sharp
fractional bound by a linkage argument.
In Section~\ref{s4} we use their directed ball construction and keep track of the
slack for each pair of vertices. This leads to a quantitative price inequality that
allows us to choose cycles satisfying simultaneous bounds on their intersections
with the rows and with differences of rows. Keeping the rows of deleted vertices
allows the comparison after the deletion process has ended. The exact count then
follows from the path systems and local exchanges of Sections~\ref{s8}--\ref{s13}.

Folz's proof~\cite{Folz} and ours both use a strengthened fractional cycle
cover inequality to identify a set of nearly $2k$ vertices, called labels
by Folz and roots here. In both proofs, two disjoint paths starting at
distinct vertices of this set form a cycle if each last vertex sends an arc
to the start of the other path. Pairing paths in this way alone may yield
fewer than $k$ cycles.

The two proofs differ in how they find these vertices and make up the
shortfall. Folz uses the sine addition formula to strengthen the cover
inequality and identifies the labels by a minimisation over families of
disjoint cycles. He first finds extra cycles, each using at most one label,
and then pairs the remaining labels. We use the potential to control
successive cycle deletions and recover some of our roots from the deleted
cycles. We then use twelve systems of paths to find local exchanges that
increase the count. Our linkage argument also gives the sharp fractional
packing bound of Theorem~\ref{Th1.3} for every $d\ge1$.

\subsection{Organisation and notation}

Section~\ref{s2} contains preliminaries. Theorem~\ref{Th1.3} is proved in
Section~\ref{s3}, and Section~\ref{s4} gives the quantitative estimate. We fix the
parameters for Theorem~\ref{Th1.2} in Section~\ref{s5}. Its proof occupies
Sections~\ref{s6}--\ref{s13}. Section~\ref{s14} contains concluding remarks.

For a digraph $D$ and a vertex $v$, write $N_D^+(v)$ for the out-neighbourhood
of $v$ and $d_D^+(v)=|N_D^+(v)|$. For $U\subseteq V(D)$ write
$N_D^+(U)=\bigcup_{v\in U}N_D^+(v)$, let $D[U]$ be the subdigraph induced by $U$,
and put $D-U=D[V(D)\setminus U]$. We omit the subscript when the digraph is clear.
We say that $v$ \emph{hits} $u$ if $vu$ is an arc, and \emph{misses} $u$ otherwise.
In particular, every vertex misses itself. A vertex misses a set if it hits no
member of that set. A path may consist of a single vertex, in which case it is
trivial. A walk may repeat vertices and arcs. A walk is closed if its first and last
vertices coincide. Every closed walk of positive length contains a cycle, and every
walk from $u$ to $v$ contains a path from $u$ to $v$. In set-theoretic expressions we
identify a path or a cycle with its vertex set. For a statement $\mathcal P$ we write
$[\mathcal P]=1$ if $\mathcal P$ holds and $[\mathcal P]=0$ otherwise.
All logarithms are natural.

\section{Preliminaries}\label{s2}

\subsection{Linkages and Menger's theorem}

Let $D$ be a digraph and let $A,B\subseteq V(D)$. An $(A,B)$-path starts in $A$
and ends in $B$. It may be trivial. A \emph{linkage} from $A$ to $B$ is a family
of pairwise disjoint $(A,B)$-paths. A set $W\subseteq V(D)$ separates $A$ from
$B$ if every $(A,B)$-path meets $W$. The set $W$ may contain vertices of $A$
and of $B$. For $v\notin B$, a $(v,B)$-fan of size $\ell$ consists of $\ell$
paths from $v$ to $B$ such that any two of them have only $v$ in common.
We use the following two forms of Menger's theorem~\cite[Chapter~5]{BG}.

\begin{lemma}\label{L2.1}
Let $D$ be a digraph, let $A,B\subseteq V(D)$ and let $\ell$ be a positive integer.
\begin{enumerate}[label=(\alph*)]
\item If there is no linkage of size $\ell$ from $A$ to $B$, then some set of fewer
than $\ell$ vertices separates $A$ from $B$.
\item Let $v\in V(D)\setminus B$. If there is no $(v,B)$-fan of size $\ell$, then
some set $W\subseteq V(D)\setminus\{v\}$ with $|W|<\ell$ meets every path from
$v$ to $B$.
\end{enumerate}
\end{lemma}

For (b), replace $v$ by $\ell$ new sources with the same out-neighbours as $v$,
and apply (a) with these sources as $A$. A linkage gives the required fan.
Otherwise a separator of size less than $\ell$ leaves at least one source, so
its original vertices already meet every path from $v$ to $B$.

Several times we need to join prescribed starting vertices to a set of possible
ends. The following lemma makes explicit the counting argument common to these
constructions. In the lemma, $E$ is the set of permitted ends.

\begin{lemma}\label{L2.2}
Let $D$ be a digraph, let $P$ and $Y$ be disjoint subsets of $V(D)$,
let $E\subseteq P\cup Y$, and let $a,b\ge0$ be integers. Let $\sim$ be a relation
between $P$ and $Y$ such that each vertex of $Y$ is related to at most $b$
vertices of $P$. Suppose that the following conditions hold.
\begin{enumerate}[label=(\roman*)]
\item Every vertex of $(P\cup Y)\setminus E$ has more than $a+b$ out-neighbours
in $Y$.
\item For every $p\in P\setminus E$ and $W\subseteq Y$ there is a path starting
at $p$, with all other vertices in $W$, whose last vertex $w$ has at most $a$
out-neighbours in $W$ and satisfies $p\sim x$ for every out-neighbour $x$ of
$w$ in $Y\setminus W$.
\end{enumerate}
Then there are pairwise disjoint paths $Q_p$, $p\in P$, such that $Q_p$ starts
at $p$, has all its other vertices in $Y$ and ends in $E$. Moreover, $Q_p$
is trivial for every $p\in P\cap E$.
\end{lemma}

\begin{proof}
Put $P'=P\setminus E$ and work in the subdigraph $D'$ on $P'\cup Y$ obtained
by retaining only the arcs with head in $Y$. A linkage of size $|P'|$ from $P'$
to $E\cap Y$ uses every vertex of $P'$ as a starting vertex. Together with
the trivial paths at vertices of $P\cap E$, it gives the assertion.

If no such linkage exists, Lemma~\ref{L2.1}(a) gives a separator
$Z\subseteq P'\cup Y$ with $|Z|<|P'|$. Set $P''=P'\setminus Z$ and
$W=Y\setminus Z$. Then
\[
 |P''|=|P'|-|Z\cap P'|>|Z|-|Z\cap P'|=|Z\cap Y|.
\]
For each $p\in P''$ take the path in (ii). This is a path of $D'-Z$. Its last
vertex $w$ cannot belong to $E$, since either $w=p\notin E$ or the path
would contradict separation. By (i), $w$ has more than $a+b$ out-neighbours
in $Y$. At most $a$ of these are in $W$, so more than $b$ belong to $Z\cap Y$.
All of the latter are related to $p$. Counting related pairs gives
\[
 (b+1)|P''|\le b|Z\cap Y|\le b|P''|,
\]
a contradiction since $P''\ne\varnothing$.
\end{proof}

In most applications the relation is simply reachability through $Y$.

\begin{lemma}\label{L2.3}
Let $D,P,Y,E,a,b$ be as in Lemma~\ref{L2.2}, and suppose that condition
(i) of that lemma holds.
Suppose that $\delta^+(D[W])\le a$ for every nonempty $W\subseteq Y$ and that
each $x\in Y$ can be reached from at most $b$ vertices $p\in P$ by a path
all of whose vertices other than $p$ lie in $Y$. Then the conclusion of
Lemma~\ref{L2.2} holds.
\end{lemma}

\begin{proof}
Use the stated reachability relation. Fix $p\in P\setminus E$ and $W\subseteq Y$.
Let $W_p$ be the vertices of $W$ reachable from $p$ through $W$. If $W_p$ is
empty, the trivial path at $p$ works in (ii), since $p$ has no out-neighbour
in $W$. Otherwise choose $w\in W_p$ with at most $a$ out-neighbours in $W_p$.
Every out-neighbour of $w$ in $W$ lies in $W_p$. A path witnessing that $w$
is reachable can be extended to any out-neighbour $x\in Y\setminus W$ of
$w$, giving $p\sim x$. Thus (ii) holds.
\end{proof}

Once these paths are found we shall use their ends to close them in pairs.

\begin{lemma}\label{L2.4}
Let $P\subseteq V(D)$ and let $Q_p$, $p\in P$, be pairwise disjoint paths,
with $Q_p$ starting at $p$ and ending at $e_p$. Distinct $p,q\in P$ form
a \emph{reciprocal pair} if $e_p$ hits $q$ and $e_q$ hits $p$.
\begin{enumerate}[label=(\alph*)]
\item Each family of disjoint reciprocal pairs gives disjoint cycles, one
on $V(Q_p)\cup V(Q_q)$ for each pair $\{p,q\}$ in the family.
\item Let $b\ge1$ be an integer. If every $e_p$ hits at least $|P|-b$ vertices
of $P\setminus\{p\}$, then disjoint reciprocal pairs cover all but at most $2b$
vertices of $P$.
\item If every vertex of $P$ belongs to at least $|P|/2$ reciprocal pairs, then
disjoint reciprocal pairs cover all but at most one vertex of $P$.
\end{enumerate}
\end{lemma}
\begin{proof}
For (a) follow $Q_p$, the arc $e_pq$, $Q_q$ and the arc $e_qp$.
The resulting cycles are disjoint because the paths are disjoint.

For (b) take a maximal family of disjoint reciprocal pairs and let $U$ be
the set of $u$ uncovered vertices. For $p\in U$, at most $b-1$ vertices of
$U\setminus\{p\}$ are missed by $e_p$. We count ordered pairs $(p,q)$ of
distinct vertices in $U$ such that $e_p$ hits $q$. There are at least $u(u-b)$
such pairs, and at most one order occurs per unordered pair, by maximality.
Hence $u(u-b)\le\binom u2$, giving the result.

For (c) take a maximum matching in the graph of reciprocal pairs. If two
vertices $x,y$ are uncovered, all their neighbours are covered. For each
matched edge $uv$, at most two of the pairs $xu,xv,yu,yv$ can be edges.
Otherwise we could replace $uv$ by two disjoint edges. The degrees of $x$
and $y$ therefore sum to at most $2\lfloor(|P|-2)/2\rfloor\le|P|-2$,
contrary to the hypothesis.
\end{proof}

\subsection{Counterexamples of minimum order}

The following contraction argument goes back to Thomassen~\cite{Thomassen}
and Alon~\cite{Alon}. See also Buci\'c~\cite{Bucic}. For a fixed pair
of parameters, Bang-Jensen, Wang and Wang~\cite[Lemmas~4.1 and~4.2 and
Proposition~4.3]{BWW} give the argument under the standing assumption $d\ge2k$.
We include the proof for $d\ge k$, since we need $d=2k-1$.

\begin{lemma}\label{L2.5}
Let $d\ge k\ge2$ be integers, and suppose that some digraph with minimum
out-degree at least $d$ does not contain $k$ disjoint cycles. Let $G$ be such
a digraph whose order $n_0$ is minimum and, subject to this, whose number
of arcs is minimum. Then the following hold.
\begin{enumerate}[label=(\alph*)]
\item Every vertex of $G$ has out-degree exactly $d$.
\item For every vertex $v$ of $G$, the subdigraph induced by its
in-neighbourhood contains a cycle.
\item $n_0\le(k-1)(d^2-d+1)$.
\end{enumerate}
\end{lemma}
\begin{proof}
Part (a) follows by deleting a single arc at a vertex of out-degree larger
than $d$ if such a vertex exists.

For (b), first allow one loop at each vertex, counted both as an outgoing
arc and as a one-vertex cycle. Every such digraph $H$ of order $N<n_0$
and minimum out-degree at least $d$ contains $k$ disjoint cycles.
Indeed $N\ge d$, and for $N=d$ every vertex carries a loop. If $N\ge d+1$,
replace all outgoing arcs at each looped vertex by arcs from it to every
other vertex. The resulting loopless digraph has minimum out-degree at least
$d$, so minimality gives $k$ disjoint cycles. Replace each cycle meeting
a formerly looped vertex by a loop at one such vertex. A cycle avoiding
these vertices is already a cycle of $H$.

Every vertex of $G$ has an in-neighbour, since otherwise we could delete it.
For each arc $uv$ of $G$, the vertices $u$ and $v$ have a common
in-neighbour. To see this, suppose they have none. Delete $u$ and add the
arc $wv$ for each former in-neighbour $w$ of $u$. No parallel arcs arise,
and $w=v$ gives a loop. All remaining out-degrees are unchanged, so the
smaller digraph has $k$ disjoint cycles by the preceding argument. All new
arcs enter $v$, so at most one of them is used in the packing. If one is
used, replace it by $wuv$, a two-cycle when $w=v$. This gives $k$ disjoint
cycles in $G$, a contradiction. Consequently every in-neighbour of $v$
has an in-neighbour in the same in-neighbourhood. This proves (b).

For (c) let $\Gamma$ be the undirected graph on $V(G)$ in which two
vertices are adjacent when they have a common in-neighbour in $G$.
The in-neighbourhoods of vertices of an independent set are disjoint, so
(b) implies that the independence number of $\Gamma$ is at most $k-1$.
By (a), $\Gamma$ has at most $n_0\binom d2$ edges. In a uniformly random
ordering, the vertices that precede all their neighbours form an independent
set. Its expected size gives
\[
 k-1\ge\sum_{x\in V(\Gamma)}\frac1{\deg_\Gamma(x)+1}
 \ge\frac{n_0}{d(d-1)+1},
\]
where the last inequality follows by convexity. This proves (c).
\end{proof}

We also use the case $k=2$ of Conjecture~\ref{C1.1}, due to
Thomassen~\cite{Thomassen}.
\begin{lemma}\label{L2.6}
Every digraph with minimum out-degree at least three contains two disjoint cycles.
\end{lemma}

\subsection{Prices}
A \emph{price vector} on a digraph $D$ is a nonnegative vector
$z=(z_v)_{v\in V(D)}$. Put $z(A)=\sum_{v\in A}z_v$ for $A\subseteq V(D)$
and write $|z|=z(V(D))$. We call $z$ \emph{feasible} if $z(C)\ge2$ for
every cycle $C$. By linear programming duality, $\nu^*(D)$ equals the minimum
of $y(V(D))$ over all $y\ge0$ with $y(C)\ge1$ for every cycle $C$.
Putting $z=2y$ gives
\[
 2\nu^*(D)=\min\{|z|: z\text{ is feasible on }D\}.
\]
Thus the required price of a cycle equals its contribution to $2\nu(D)$
when it belongs to a maximum packing.

The price of a walk is the sum of the prices of its vertices, counted with
multiplicity. In a closed walk the first and last occurrences of the initial
vertex are counted only once between them. Every closed walk of positive
length contains a cycle. Hence for feasible prices every such walk has
price at least two.

For prices in $[0,1]$ we write
\[
 \lambda_v=z_v(1-z_v),\qquad \Lambda_z(A)=\sum_{v\in A}\lambda_v,\qquad
 \Lambda_z=\Lambda_z(V(D)).
\]
When prices are defined only on $S$, we use $\Lambda_z=\Lambda_z(S)$.
If $z_v$ is the probability that a random row contains $v$, then $\lambda_v$
is the variance of the corresponding indicator.

\subsection{Concentration inequalities}

We record standard inequalities from~\cite[Appendix~A]{AS}
and~\cite[Chapter~2]{BLM}.
\begin{lemma}\label{L2.7}
Let $X$ be a sum of independent random variables taking values in $[0,1]$,
and let $0\le\mu_-\le\mathbb EX\le\mu_+$.
\begin{enumerate}[label=(\alph*)]
\item If $0<\delta\le1$, then
$\mathbb P(X\le (1-\delta)\mu_-)\le\exp(-\delta^2\mu_-/2)$.
\item If $0<\delta\le1$, then
$\mathbb P(X\ge (1+\delta)\mu_+)\le\exp(-\delta^2\mu_+/3)$.
\item For each real $x$, we have
$\mathbb P(X\ge x)\le\exp((e-1)\mu_+-x)$.
\item Let $Y$ be a sum of independent random variables, each differing
from its mean by at most one in absolute value, with $\operatorname{Var}Y\le s_0$.
For every $s>0$,
\[
 \mathbb P(Y\le\mathbb EY-s)
 \le\exp\left(-\frac{s^2}{2s_0+2s/3}\right).
\]
\end{enumerate}
\end{lemma}

Parts (a) and (b) are Chernoff bounds. Part (c) follows by applying Markov's
inequality to $e^X$ and using $\mathbb E e^{X_i}\le1+(e-1)\mathbb E X_i
\le\exp((e-1)\mathbb E X_i)$ for each summand $X_i$. Part (d) is Bernstein's
inequality.

\section{The sharp fractional bound}\label{s3}

By the duality formula of Section~\ref{s2}, Theorem~\ref{Th1.3} is the case
$r=\delta^+(D)$ of the following statement.

\begin{theorem}\label{Th3.1}
Let $D$ be a digraph and let $r$ be a positive integer with $\delta^+(D)\ge r$.
Then every feasible price vector $z$ on $D$ satisfies $|z|\ge r+1$.
\end{theorem}
\begin{proof}
We use induction on the order of $D$, allowing the parameter $r$ to vary.
A one-vertex digraph has minimum out-degree zero, so there is nothing to prove
in that case.

For $Y\subseteq V(D)$ let $\partial^+Y=N^+(Y)\setminus Y$ and
$b(Y)=|\partial^+Y|$. Since $b(Y)+|Y|$ is the size of the union of the sets
$\{y\}\cup N^+(y)$ over $y\in Y$, the function $b$ is submodular. Thus
\[
 b(Y_1\cup Y_2)+b(Y_1\cap Y_2)\le b(Y_1)+b(Y_2)
 \qquad(Y_1,Y_2\subseteq V(D)).
\]
Call $Q\subseteq V(D)$ \emph{full} if
\[
 b(Y)+|Y\cap Q|\ge r\qquad\text{for every nonempty }Y\subseteq V(D).
\]
The set $V(D)$ is full, since $b(Y)+|Y|=|Y\cup N^+(Y)|\ge r+1$ for every
nonempty $Y$. Choose an inclusion-minimal full set $Q$. Taking $Y=V(D)$
shows that $|Q|\ge r$.

Call a nonempty set $Y$ \emph{tight} if $b(Y)+|Y\cap Q|=r$. For each
$x\in Q$, the set $Q\setminus\{x\}$ fails to be full, so some nonempty $Y$
satisfies $b(Y)+|Y\cap(Q\setminus\{x\})|<r$. It follows that $x\in Y$
and $Y$ is tight. Moreover, $Y\mapsto b(Y)+|Y\cap Q|$ is submodular and
is at least $r$ on nonempty sets. If two tight sets intersect, applying
submodularity to them forces both their union and their intersection to be tight.

\smallskip
\noindent\emph{Case 1. $|Q|>r$.}
The set $V(D)$ is not tight. Let $Y_1,\ldots,Y_s$ be the inclusion-maximal
tight sets that meet $Q$. They are proper subsets, they are pairwise disjoint,
and they cover $Q$. Put $r_i=|Y_i\cap Q|=r-b(Y_i)\ge1$. For a vertex in $Y_i$
all its out-neighbours outside $Y_i$ lie in $\partial^+Y_i$. Hence
$\delta^+(D[Y_i])\ge r-b(Y_i)=r_i$. The restriction of $z$ to $Y_i$ is
feasible on $D[Y_i]$, so induction gives $z(Y_i)\ge r_i+1$. Summing,
\[
 |z|\ge\sum_{i=1}^s(r_i+1)=|Q|+s>r+1 .
\]

\noindent\emph{Case 2. $|Q|=r$.}
First we show that every set $A$ of $r$ vertices has a linkage of size $r$
to $Q$. Otherwise Lemma~\ref{L2.1}(a) gives a set $W$ with $|W|<r$
separating $A$ from $Q$. Let $Y$ be the vertices reachable from
$A\setminus W$ in $D-W$. Then $Y$ is nonempty, $Y\cap Q=\varnothing$
and $\partial^+Y\subseteq W$. This contradicts the fullness of $Q$.

For each $p\in Q$, take a linkage from $r$ out-neighbours of $p$ to $Q$ of
size $r$. Its paths are disjoint and use all of $Q$ as endpoints. In particular
none has an internal vertex in $Q$. For each $q\in Q$, write $a_{pq}$ for the initial
vertex of the linkage path ending at $q$. Prepend the arc $pa_{pq}$ to that
path to obtain $P_{pq}$. For $q\ne p$ this is a path from $p$ to $q$,
and $P_{pp}$ is a closed walk of positive length. For fixed $p$, the sets of
internal vertices of $P_{pq}$, $q\in Q$, are pairwise disjoint and avoid $Q$.

Consider the $r$ closed walks $P_{pp}$ together with the $\binom r2$ closed walks
$P_{pq}P_{qp}$, one for each unordered pair of distinct vertices of $Q$. Each has price at
least two. Every vertex $p\in Q$ occurs once on $P_{pp}$ and once on each of the
$r-1$ walks indexed by a pair containing $p$. A vertex outside $Q$ occurs only
as an internal vertex, at most once for each starting vertex $p$ of the constituent
walks $P_{pq}$. This counts multiplicities even when $P_{pq}$ and $P_{qp}$
intersect internally. We conclude that
\[
 r|z|\ge2\left(r+\binom r2\right)=r(r+1).
\]
This completes the induction.
\end{proof}

\section{A quantitative price inequality}\label{s4}

Theorem~\ref{Th3.1} gives $|z|-r\ge1$. We now give a second lower bound
on this difference. The dependence on $\Lambda_z$ allows us to control the sampling
errors in Section~\ref{s6}.

\begin{lemma}\label{L4.1}
Let $r\ge1$ be an integer, let $D$ have $\delta^+(D)\ge r$, and let $z$ be a
feasible price vector on $D$ with all entries in $[0,1]$. Then
\[
 |z|-r\ge\kappa\Lambda_z,\qquad \kappa=\frac{1}{2000}.
\]
\end{lemma}

We use the directed balls from the proof of Bang-Jensen, Wang and
Wang~\cite[Lemma~5.1]{BWW}, scaling the arc lengths by two.
We need neither strong connectivity nor strict positivity of the prices.
After integrating uniformly over the radius, we retain the slack for each
unordered pair. If the total slack is small, the pairs with small slack give
a weighted oriented graph with small total weight of missing pairs and no directed triangle.
A lower bound on its minimum weighted out-degree will give a contradiction.

\begin{proof}
Write $\Lambda=\Lambda_z$ and $\Delta_z=|z|-r$. Suppose for a contradiction
that $\Delta_z<\kappa\Lambda$. By Theorem~\ref{Th3.1}, $\Delta_z\ge1$,
so $\Lambda>2000$.

Give each arc $uv$ the length $z_u$. Let $d_{ij}$ be the minimum length
of a path from $i$ to $j$, with $d_{ii}=0$ and $d_{ij}=\infty$ when $j$
is unreachable. Thus $d_{ij}\ge z_i$ for $j\ne i$. For each arc $jk$
we have $d_{ik}\le d_{ij}+z_j$. For distinct $i,j$ with both distances finite,
two shortest paths concatenate to a closed walk of positive length and price
$d_{ij}+d_{ji}$. Feasibility therefore implies
\[
 d_{ij}+d_{ji}\ge2\qquad (i\ne j).
\]
Put $x_{ij}=\min\{1,d_{ij}\}$. For each pair of distinct vertices at least
one of $x_{ij},x_{ji}$ is one. Define
\[
 c_{ij}=z_i z_j(x_{ij}-z_i)-z_i(1-z_j)\min\{z_j,1-x_{ij}\},
 \qquad s_{ij}=c_{ij}+c_{ji}.
\]

\noindent\textit{Step 1. Integrating the ball inequality.}
We claim that for every vertex $i$,
\begin{equation}\label{eq:ball}
 \sum_{j\ne i}c_{ij}\le\lambda_i\Delta_z .
\end{equation}
Write $a=z_i$. If $a=1$ then $x_{ij}=1$ for $j\ne i$ and both sides vanish.
For $a<1$ and $a<\xi<1$ put
\[
 B_\xi=\{j:d_{ij}+z_j\le\xi\},\qquad
 \partial B_\xi=\{j:d_{ij}\le\xi<d_{ij}+z_j\}.
\]
We have $i\in B_\xi$, and every out-neighbour of $B_\xi$ lies in
$B_\xi\cup\partial B_\xi$. Thus $r\le|\partial B_\xi|+z(B_\xi)$.
Indeed, if $|\partial B_\xi|<r$, then $D[B_\xi]$ has minimum out-degree
at least $r-|\partial B_\xi|\ge1$, so the assertion follows from
Theorem~\ref{Th3.1}. Consequently
\[
 \Delta_z\ge |z|-z(B_\xi)-|\partial B_\xi|
 =\sum_j\bigl(z_j[j\notin B_\xi]-[j\in\partial B_\xi]\bigr).
\]
The term for $i$ vanishes. For $j\ne i$, put $b=z_j$ and $x=x_{ij}$.
The term for $j$ is $b$ for $\xi<d_{ij}$, is $b-1$ for
$d_{ij}\le\xi<d_{ij}+b$, and is zero thereafter. The first two intervals
intersect $(a,1)$ in lengths $x-a$ and $\min\{b,1-x\}$, respectively.
This includes the case $d_{ij}=\infty$. Integrating and multiplying by $a$
gives~\eqref{eq:ball}.

\smallskip
\noindent\textit{Step 2. The contribution of a pair.}
Summing~\eqref{eq:ball} over the vertices yields
\begin{equation}\label{eq:pairs}
 \sum_{\{i,j\}}s_{ij}\le\Lambda\Delta_z,
\end{equation}
where the sum is over unordered pairs of distinct vertices. Order a given
pair so that $x_{ji}=1$ and write $a=z_i,b=z_j,x=x_{ij}$. Now
$c_{ji}=ab(1-b)$, and hence
\begin{align*}
 s_{ij}
 &=ab(x-a)+a(1-b)\bigl(b-\min\{b,1-x\}\bigr)\\
 &=ab(x-a)+a(1-b)\max\{0,x+b-1\}.
\end{align*}
Both terms are nonnegative. Since $ab$ and $a(1-b)$ are each at least
$\lambda_i\lambda_j$, we have
\begin{equation}\label{eq:pairlower}
 s_{ij}\ge\lambda_i\lambda_j(2x_{ij}-z_i+z_j-1).
\end{equation}
If also $x_{ij}=1$, then
$s_{ij}=\lambda_i z_j+\lambda_j z_i\ge2\lambda_i\lambda_j$.

\smallskip
\noindent\textit{Step 3. An auxiliary oriented graph.}
Put $V_+=\{i:\lambda_i>0\}$. We define an oriented graph $\Theta$ on $V_+$.
For each pair in $V_+$ with
$s_{ij}<\lambda_i\lambda_j/3$ exactly one of $x_{ij},x_{ji}$ is smaller
than one. Put the arc $ij$ in $\Theta$ if $x_{ij}<1$ for such a pair.
There are no other arcs. For each arc $ij$, $x_{ij}=d_{ij}$ and $x_{ji}=1$,
so~\eqref{eq:pairlower} implies
\begin{equation}\label{eq:shift}
 d_{ij}+\frac{z_j-z_i}{2}<\frac23.
\end{equation}
The graph $\Theta$ has no directed triangle. Indeed, if $ij,jk,ki$ were
arcs, summing~\eqref{eq:shift} around this triangle would cancel the price
differences and give $d_{ij}+d_{jk}+d_{ki}<2$. Three shortest paths in $D$
would then give a closed walk of price less than two. Also $z_i+z_j<4/3$ on each arc
since $d_{ij}\ge z_i$. For an in-neighbour $j$ of $i$ we have $x_{ij}=1$
and $c_{ij}=\lambda_i z_j\ge\lambda_i\lambda_j$.

Every nonadjacent pair in $V_+$ has $s_{ij}\ge\lambda_i\lambda_j/3$.
Since all pair contributions are nonnegative,~\eqref{eq:pairs} gives
\[
 \sum_{\{i,j\}\text{ nonadjacent in }\Theta}\lambda_i\lambda_j
 \le3\Lambda\Delta_z<3\kappa\Lambda^2 .
\]

\noindent\textit{Step 4. A weighted out-neighbourhood.}
Give vertex $i$ weight $\lambda_i$, and let $\bar\lambda(i)$ be the total
weight of the other vertices in $V_+$ nonadjacent to $i$.
Double counting the missing pairs gives
$\sum_{i\in V_+}\lambda_i\bar\lambda(i)<6\kappa\Lambda^2$.
Let $V_1=\{i\in V_+:\bar\lambda(i)\le0.03\Lambda\}$. Then
\[
 \Lambda_z(V_+\setminus V_1)
 < \frac{6\kappa\Lambda^2}{0.03\Lambda}=0.1\Lambda.
\]
The vertices of $V_1$ of price greater than $2/3$ are pairwise nonadjacent.
If any exists, its own weight plus its non-neighbour weight is at most
$1/4+0.03\Lambda$. Hence the set $V_2=\{i\in V_1:z_i\le2/3\}$ has weight
\[
 \Lambda_z(V_2)>\Lambda-0.1\Lambda-0.03\Lambda-1/4>0.86\Lambda .
\]

Fix $i\in V_2$ and put $a=z_i$. Let $w$ be the weight of all in-neighbours
of $i$ in $\Theta$. For such a neighbour $j$ we have
$c_{ij}\ge\lambda_i\lambda_j$, and for every $j\ne i$ we have
$c_{ij}\ge-a\lambda_j$. Thus~\eqref{eq:ball} gives
\[
 \lambda_i\Delta_z\ge\lambda_i w-a(\Lambda-w),\qquad
 w\le\frac{\Lambda+(1-a)\Delta_z}{2-a}\le\tfrac34(1+\kappa)\Lambda<0.76\Lambda.
\]
Here $0<a\le2/3$. The out-neighbours of $i$ in $V_2$ therefore have weight
at least
\[
 \Lambda_z(V_2)-\lambda_i-0.76\Lambda-0.03\Lambda
 >0.07\Lambda-1/4>0.06\Lambda .
\]

Choose $v\in V_2$ with minimum out-neighbour weight $\mu$ in $\Theta[V_2]$,
and let $N$ be its out-neighbours there. For $u\in N$, every out-neighbour
$y$ of $u$ in $V_2\setminus N$ is nonadjacent to $v$. Indeed $y\ne v$
since $\Theta$ is oriented, and $yv$ would complete a directed triangle.
These outside neighbours have weight at most $0.03\Lambda<\mu/2$.
By the choice of $v$, each $u\in N$ has out-neighbour weight greater than
$\mu/2$ inside $N$. Multiplying by $\lambda_u$ and summing gives
\[
 \frac{\mu^2}{2}
 <\sum_{uy\in E(\Theta[N])}\lambda_u\lambda_y
 \le\sum_{\{u,y\}\subseteq N}\lambda_u\lambda_y
 \le\frac{\Lambda_z(N)^2}{2}=\frac{\mu^2}{2}.
\]
This contradiction proves the lemma.
\end{proof}

\section{Parameters}\label{s5}

Fix an integer $k\ge 10^{9000}$ and put $d=2k-1$. Suppose that
Theorem~\ref{Th1.2} fails at $k$. Among all digraphs with minimum out-degree
at least $d$ and without $k$ disjoint cycles, choose $G$ of minimum order and,
subject to this, with the fewest arcs. By Lemma~\ref{L2.5},
\[
 |V(G)|\le(k-1)(d^2-d+1)\le d^3,\qquad
 d_G^+(v)=d\quad(v\in V(G)),\qquad 2\nu(G)\le d-1.
\]
We shall derive a contradiction. Write $n=d^3$, an upper bound on the
order of $G$ and of all its subdigraphs. We use the following parameters.
\[
\begin{gathered}
 L=10\log(2d),\quad\varepsilon=10^{-7},\quad\kappa=\frac1{2000},\quad
 K=10^{17},\quad M=10^{27}L,\quad \tau=64ML,\\
 T=10^{36}L^2,\quad B=8TL,\quad R=\lceil10^{110}L^5\rceil,\quad
 H=\lceil10^{255}L^{12}\rceil,\quad h=\lceil10^{540}L^{26}\rceil,\\
 \alpha=1-\frac1L,\qquad \sigma=\frac{\varepsilon R}{10^6d},\qquad
 \rho=d^{-4/5},\qquad t=\lceil H/\rho\rceil,\qquad\eta=d^{0.96}.
\end{gathered}
\]
Here $\kappa$ is the constant from Lemma~\ref{L4.1}. The additive error
in Proposition~\ref{P6.5} is $B$. We allow errors of order $R$ when recovering
roots in Sections~\ref{s7} and~\ref{s8}, and of orders $H$ and $h$ after
successive applications of the separation lemma in Sections~\ref{s9}
and~\ref{s10}. The sparse samples in Section~\ref{s10} have density $\rho$,
and $\eta$ bounds the number of roots excluded in Section~\ref{s11}.

\begin{lemma}\label{L5.1}
These choices give the following estimates.
\begin{enumerate}
\item[(a)] $L>10^4$, $(n+1)^2\le e^L$ and $\log n\le0.3L$.
\item[(b)] $10^{70}BL\le R$, $10^{26}R^2L\le H$,
$10^{20}H^2L\le h\le t$ and $\rho\le1/512$.
\item[(c)] $10^{24}R^2<d$ and $10^{14}B/R<10^{-50}$.
\item[(d)] $4(12000h)^3d^{3/5}\le d^{0.84}$.
\item[(e)] $10^{15}tHh+100hd^{0.84}+10^5h^3\le\eta$ and $10^6\cdot12^3\eta\le d$.
\end{enumerate}
\end{lemma}

We prove Lemma~\ref{L5.1} in Appendix~\ref{app}. We shall also use elementary
consequences of the definitions, such as $3\tau<T/2$ and $T<R/100$.
Section~\ref{s6} is independent of the choice of $G$. It applies to every
nonempty digraph on at most $n=d^3$ vertices for any integer $d\ge10^{9000}$
with the parameters defined above.

\section{A potential on the rows}\label{s6}

Let $D$ be any nonempty digraph with at most $n=d^3$ vertices. For
$\varnothing\ne S\subseteq V(D)$ put
\[
 A_i(S)=N_D^+(i)\cap S\quad(i\in V(D)),\qquad
 r(S)=\min_{i\in V(D)}|A_i(S)|.
\]
We call $A_i(S)$ the \emph{row} of $i$ in $S$ and abbreviate it to $A_i$
when $S$ is fixed. Deleting a vertex removes a column of the incidence
matrix of the rows. We keep every row, including those indexed by
vertices outside $S$. This convention lets us compare distributions on
the same index set before and after a deletion.

For a probability vector $\pi$ on $V(D)$, define the price of $v\in S$ by
\[
 z_v=\sum_i\pi_i[v\in A_i].
\]
Thus $0\le z_v\le1$ and $z(S)=\sum_i\pi_i|A_i|\ge r(S)$. These prices
need not be feasible. We shall choose $\pi$ by minimising a function of
the total price and two penalty terms. For $x\in[0,1]^S$ let
\[
 \omega_i(x)=\sum_{v\in S}([v\in A_i]-x_v)^2,\qquad
 \Psi(\pi)=\sum_i\pi_i^\alpha,\qquad
 E_S(\pi)=\min_{x\in[0,1]^S}\sum_i\pi_i^\alpha\omega_i(x),
\]
where $0^\alpha=0$. Unless otherwise indicated, sums over rows run over
$V(D)$. Completing the square separately in each coordinate gives the
unique minimiser $x(\pi)$ and the minimum
\[
 x_v(\pi)=\frac{\sum_i\pi_i^\alpha[v\in A_i]}{\Psi(\pi)},\qquad
 E_S(\pi)=\Psi(\pi)\sum_{v\in S}x_v(\pi)(1-x_v(\pi)).
\]
Define
\[
 \mathcal F_S(\pi)=z(S)-\tau\left(\Psi(\pi)+
       \log\left(1+\frac{E_S(\pi)}{T}\right)\right),\qquad
 F(S)=\min_\pi\mathcal F_S(\pi).
\]
We shall use the curvature of the first penalty in every coordinate.
The second gives a stronger estimate on rows containing many vertices
of small price.

\begin{lemma}\label{L6.1}
Let $\varnothing\ne S\subseteq V(D)$.
\begin{enumerate}[label=\textup{(\alph*)}]
\item Every probability vector $\pi$ satisfies
$1\le\Psi(\pi)\le e^{0.3}$ and $0\le E_S(\pi)\le n\Psi(\pi)/4$.
Moreover, $r(S)-TL\le F(S)\le r(S)$.
\item The minimum defining $F(S)$ is attained, and every minimiser has
strictly positive coordinates.
\end{enumerate}
Fix such a minimiser $\pi$ and its price vector $z$. Write
$x=x(\pi)$, $\omega_i=\omega_i(x)$, $E=E_S(\pi)$ and $\Lambda=\Lambda_z(S)$.
\begin{enumerate}[label=\textup{(\alph*)},start=3]
\item There is a real $\gamma<r(S)$ such that
\[
 |A_i|-\tau\alpha\pi_i^{\alpha-1}
       \left(1+\frac{\omega_i}{T+E}\right)=\gamma
       \qquad(i\in V(D)).
\]
\item $r(S)\le z(S)\le r(S)+3\tau$.
\item $E\le4\Lambda+2$.
\item If $\ell_i=|\{v\in A_i:z_v\le1/4\}|$, then $\omega_i\ge\ell_i/4$.
\end{enumerate}
\end{lemma}

\begin{proof}
(a) We have $\pi_i^\alpha\ge\pi_i$. By concavity,
$\sum_{j=1}^N u_j^\alpha\le N^{1-\alpha}(\sum_{j=1}^N u_j)^\alpha$
for $u_j\ge0$. Hence $1\le\Psi(\pi)\le n^{1/L}\le e^{0.3}$ by
Lemma~\ref{L5.1}(a). The formula for $E_S$ gives the stated bound
since $x_v(1-x_v)\le1/4$. In particular $E_S(\pi)/T\le n$, so the
total penalty is at most $\tau(e^{0.3}+1+\log n)\le TL$.
This proves the lower bound on $F(S)$. Concentrating all mass on a
smallest row proves the upper bound.

(b) The explicit formulas show that $\mathcal F_S$ is continuous on the
compact simplex. Suppose a minimiser has $\pi_j=0$ and choose $i$ with
$\pi_i>0$. Move mass $u\in(0,\pi_i/2]$ from $i$ to $j$, obtaining
$\pi'$. For $c=(\pi_i/2)^{\alpha-1}$ the mean value theorem gives
$\pi_i^\alpha-(\pi_i-u)^\alpha\le cu$. Thus
$\Psi(\pi')-\Psi(\pi)\ge u^\alpha-cu$. At $x'=x(\pi')$ we have
\[
 E_S(\pi')\ge\sum_k\pi_k^\alpha\omega_k(x')-cu\omega_i(x')
             \ge E_S(\pi)-cun.
\]
The derivative of $\log(1+s/T)$ on $s\ge0$ is at most $1/T$, and the
total price increases by at most $un$. Consequently
\[
 \mathcal F_S(\pi')-\mathcal F_S(\pi)
 \le un-\tau u^\alpha+\tau cu(1+n/T)<0
\]
for all sufficiently small $u>0$, since $\alpha<1$. This is impossible.

(c) The formulas extend differentiably to the positive orthant.
At $x=x(\pi)$ the derivatives of $\sum_k\pi_k^\alpha\omega_k(x)$
with respect to $x$ vanish, since this quadratic is minimised there
even over $\mathbb R^S$. The chain rule therefore gives
$\partial E_S/\partial\pi_i=\alpha\pi_i^{\alpha-1}\omega_i$.
The displayed expression in (c) is precisely
$\partial\mathcal F_S/\partial\pi_i$. By (b) we may transfer a small
amount of mass in either direction between any two coordinates, so
all these derivatives have a common value $\gamma$. Evaluating at a
smallest row gives $\gamma<r(S)$.

(d) Multiplying (c) by $\pi_i$ and summing gives
\[
 z(S)=\gamma+\tau\alpha\left(\Psi(\pi)+\frac{E}{T+E}\right)
       \le r(S)+\tau(e^{0.3}+1).
\]
The lower bound follows by averaging the row sizes.

(e) Use $x_v^\circ=[z_v>1/2]$ in the minimum defining $E$.
The resulting sum contains one term $\pi_i^\alpha$ for each pair
$(i,v)$ with $[v\in A_i]\ne x_v^\circ$. For fixed $v$ the corresponding
$\pi_i$ sum to $\min\{z_v,1-z_v\}\le2z_v(1-z_v)$. Applying the concavity
bound in (a) to at most $n^2$ terms gives
\[
 E\le n^{2/L}(2\Lambda)^\alpha
   \le e^{0.6}\max\{1,2\Lambda\}\le4\Lambda+2.
\]

(f) If $z_v\le1/4$, then
$1-x_v=\sum_{k:v\notin A_k}\pi_k^\alpha/\Psi(\pi)
\ge(1-z_v)/\Psi(\pi)\ge3e^{-0.3}/4>1/2$.
Each such $v$ in $A_i$ contributes at least $1/4$ to $\omega_i$.
\end{proof}

\begin{lemma}\label{L6.2}
Use the notation of Lemma~\ref{L6.1} and put
$M_i=M(1+\ell_i/(T+\Lambda))$. Every probability vector $q$ satisfies
\[
 \mathcal F_S(q)-F(S)\ge
 \sum_i M_i\frac{(q_i-\pi_i)^2}{\max\{q_i,\pi_i\}}.
\]
\end{lemma}

\begin{proof}
For $0<u\le1$ and $0\le y\le1$ we have
\[
 y^\alpha\le u^\alpha+\alpha u^{\alpha-1}(y-u)
                    -\frac{(y-u)^2}{3L\max\{u,y\}}.
\]
Indeed, for $y>0$ the negative of the second derivative of $s^\alpha$
between $u$ and $y$ is $\alpha(1-\alpha)s^{\alpha-2}
\ge2/(3L\max\{u,y\})$. Apply Taylor's theorem, then use continuity
for $y=0$.

Using $x(\pi)$ as a trial point gives $E_S(q)\le\sum_iq_i^\alpha\omega_i$.
The tangent line to $\log(1+s/T)$ at $s=E$ thus gives
\[
 \log\frac{T+E_S(q)}{T+E}
 \le\frac{1}{T+E}\sum_i(q_i^\alpha-\pi_i^\alpha)\omega_i .
\]
Apply the power inequality with $(u,y)=(\pi_i,q_i)$ to obtain
\begin{align*}
 \mathcal F_S(q)-F(S)
 &\ge \sum_i(q_i-\pi_i)|A_i|
       -\tau\sum_i(q_i^\alpha-\pi_i^\alpha)
          \left(1+\frac{\omega_i}{T+E}\right)\\
 &\ge \gamma\sum_i(q_i-\pi_i)+
   \frac{\tau}{3L}\sum_i\left(1+\frac{\omega_i}{T+E}\right)
                    \frac{(q_i-\pi_i)^2}{\max\{q_i,\pi_i\}},
\end{align*}
where we used Lemma~\ref{L6.1}(c). The linear sum vanishes. By
Lemma~\ref{L6.1}(e),(f), we have $T+E\le4(T+\Lambda)$ and
$\omega_i\ge\ell_i/4$. Thus the coefficient of the $i$th quotient is
at least $(64M/3)(1+\ell_i/(16(T+\Lambda)))\ge M_i$.
\end{proof}

\begin{lemma}\label{L6.3}
Use the notation of Lemma~\ref{L6.1}. Let $C$ be a cycle of $D[S]$
such that $S'=S\setminus V(C)\ne\varnothing$, $z(C)\le5$ and
\[
 |A_i\cap V(C)|\le100KL\left(1+\frac{\ell_i}{T+\Lambda}\right)
 \qquad(i\in V(D)).
\]
Then $F(S)-F(S')\le z(C)+\frac{\varepsilon}{2}\Lambda_z(C)$.
\end{lemma}

\begin{proof}
Use $M_i$ as in Lemma~\ref{L6.2}. Write $c_i=|A_i\cap V(C)|$ and
$\mu=z(C)=\sum_i\pi_ic_i$.
Let $q$ minimise $\mathcal F_{S'}$. At this fixed distribution, deletion
reduces the total price by $\sum_iq_ic_i$ and cannot increase the
quadratic minimum, since we can restrict $x(q)$ for $S$ to $S'$.
Thus $F(S')\ge\mathcal F_S(q)-\sum_iq_ic_i$. By Lemma~\ref{L6.2}
and $\sum_i(q_i-\pi_i)=0$,
\[
 F(S)-F(S')-\mu\le
 \sum_i\left((q_i-\pi_i)(c_i-\mu)-
      M_i\frac{(q_i-\pi_i)^2}{\max\{q_i,\pi_i\}}\right).
\]
We have $|c_i-\mu|\le\max\{c_i,5\}\le\varepsilon M_i/10$ since
$100KL=\varepsilon M/10$. If $|q_i-\pi_i|\ge\varepsilon\pi_i/4$,
then $\max\{q_i,\pi_i\}\le\pi_i+|q_i-\pi_i|$ gives
$|q_i-\pi_i|/\max\{q_i,\pi_i\}\ge\varepsilon/(4+\varepsilon)$.
The corresponding summand is nonpositive. Bounding the others gives
\[
 F(S)-F(S')-\mu
 \le\frac{\varepsilon}{4}\sum_i\pi_i|c_i-\mu|
 \le\frac{\varepsilon}{4}\sum_{v\in C}\sum_i
            \pi_i\big|[v\in A_i]-z_v\big|
 =\frac{\varepsilon}{2}\Lambda_z(C),
\]
since the inner sum is $z_v(1-z_v)+(1-z_v)z_v$.
\end{proof}

We next find a cycle for which Lemma~\ref{L6.3} applies. We perturb the
prices before sampling so that the gain in Lemma~\ref{L4.1} covers
both the sampling error and the change of minimiser.

\begin{lemma}\label{L6.4}
Suppose $r(S)\ge2T$. Let $\pi$ minimise $\mathcal F_S$, let $z$ be
its price vector and put $\Lambda=\Lambda_z(S)$. Define
\[
 \vartheta=\frac{\varepsilon\Lambda-T}{z(S)},\qquad
 \vartheta^+=\max\{\vartheta,0\},\qquad \phi=\frac{KL}{T+\Lambda}.
\]
There is a cycle $C$ in $D[S]$ with the following properties, where
$S'=S\setminus V(C)$.
\begin{enumerate}[label=\textup{(\alph*)}]
\item $z(C)<4$ and $S'\ne\varnothing$.
\item $F(S)-F(S')<(2+\vartheta^+)/(1+\vartheta)\le 2+4T/r(S)$.
\item $|V(C)\cap(A_i\setminus A_j)|\le4\phi|A_i\setminus A_j|+8L$
for all $i,j\in V(D)$.
\item If $z(S)\le d$ and $\Lambda\ge R/100$, then
$F(S)-F(S')<2-\sigma$ and
\[
 |V(C)\cap(A_i\setminus A_j)|
 \le10^4KL\left(1+\frac{|A_i\setminus A_j|}{R}\right)
 \qquad(i,j\in V(D)).
\]
\end{enumerate}
\end{lemma}

\begin{proof}
\emph{Perturbing the prices.}
Since $z(S)\ge2T$ and $\Lambda\le z(S)$, we have
$-1/2\le\vartheta\le\varepsilon$. For $v\in S$ put
\[
 y_v=\min\{1,(1+\vartheta)z_v+\varepsilon z_v(1-z_v)\},
 \qquad y_v^\circ=y_v-\kappa y_v(1-y_v).
\]
For $A\subseteq S$ write
$\operatorname{def}_y(A)=\sum_{v\in A}y_v^\circ=y(A)-\kappa\Lambda_y(A)$.
Since $z_v\in[0,1]$, truncation at $1$ can only decrease the distance
from $z_v$. In particular
\[
 z_v/2\le y_v\le2z_v,\qquad
 |y_v-z_v|\le|\vartheta|z_v+\varepsilon z_v(1-z_v),\qquad
 \sum_{v\in S}|y_v-z_v|\le T+2\varepsilon\Lambda.
\]
We have $1-y_v\ge(1-\varepsilon)(1-z_v)-\vartheta^+z_v$.
First using $1-y_v\ge0$, we obtain
\[
 y_v(1-y_v)\ge\tfrac12 z_v(1-y_v)
 \ge\tfrac12\big((1-\varepsilon)z_v(1-z_v)-\vartheta^+z_v^2\big).
\]
Now $\vartheta^+z(S)\le\varepsilon\Lambda$, and $u(1-u)$ is
$1$-Lipschitz on $[0,1]$. Summation gives
\[
 0.49\Lambda\le\tfrac12\big((1-\varepsilon)\Lambda-\vartheta^+z(S)\big)
 \le\Lambda_y(S)\le\Lambda+T+2\varepsilon\Lambda.
\]
Also $y(S)\le(1+\vartheta)z(S)+\varepsilon\Lambda
=z(S)+2\varepsilon\Lambda-T$. Since $3\tau<T/2$ and
$\kappa\ge100\varepsilon$, Lemma~\ref{L6.1}(d) gives
\[
 \operatorname{def}_y(S)\le r(S)+3\tau-T+(2\varepsilon-0.49\kappa)\Lambda
 \le r(S)-T/2-47\varepsilon\Lambda .
\]

\emph{Sampling the vertices.}
Include each $v\in S$ in $Y$ independently with probability
$\phi_v=\phi(1+\varepsilon(1-z_v))\le2\phi<1$.
For each row set
\[
 \zeta_i=\sum_{v\in A_i}(1-z_v),\qquad
 \operatorname{sur}_i=|Y\cap A_i|-\operatorname{def}_y(Y)
       =\sum_{v\in S}c_{iv}[v\in Y],\qquad
 c_{iv}=[v\in A_i]-y_v^\circ.
\]
The slight increase in the sampling probability for small prices gives
a term proportional to $\zeta_i$. Indeed $0\le y_v^\circ\le2z_v$, so
\begin{align*}
 \mathbb E\operatorname{sur}_i
 &=\phi\left(|A_i|-\operatorname{def}_y(S)+\varepsilon\zeta_i
                 -\varepsilon\sum_{v\in S}(1-z_v)y_v^\circ\right)\\
 &\ge\phi(T/2+45\varepsilon\Lambda+\varepsilon\zeta_i)
 \ge\phi\varepsilon(T+\Lambda+\zeta_i).
\end{align*}
To control the variance, note that
\[
 \sum_{v\in S}\big|[v\in A_i]-z_v\big|
 =\zeta_i+z(S\setminus A_i)=2\zeta_i+z(S)-|A_i|\le2\zeta_i+3\tau .
\]
The triangle inequality therefore yields
\begin{align*}
 \sum_{v\in S}|c_{iv}|
 &\le 2\zeta_i+3\tau+\sum_{v\in S}|z_v-y_v|+\kappa\Lambda_y(S)\\
 &\le 2\zeta_i+3\tau+T+2\varepsilon\Lambda
              +\kappa(\Lambda+T+2\varepsilon\Lambda)
 \le 2(T+\Lambda+\zeta_i).
\end{align*}
Since $|c_{iv}|\le1$, each centred summand has absolute value at most
one. Independence gives
\[
 \operatorname{Var}(\operatorname{sur}_i)
 =\sum_{v\in S}c_{iv}^2\phi_v(1-\phi_v)
 \le2\phi\sum_{v\in S}|c_{iv}|\le4\phi(T+\Lambda+\zeta_i).
\]
Apply Lemma~\ref{L2.7}(d) with $s=\phi\varepsilon(T+\Lambda+\zeta_i)$
to obtain
\[
 \mathbb P(\operatorname{sur}_i\le0)
 \le\exp\left(-\frac{\phi\varepsilon^2(T+\Lambda+\zeta_i)}
                         {8+2\varepsilon/3}\right)
 \le\exp(-K\varepsilon^2 L/9)\le e^{-100L}.
\]

For fixed $A\subseteq S$, the mean of $|Y\cap A|$ is at most
$2\phi|A|$. Lemma~\ref{L2.7}(c) bounds the probability that
$|Y\cap A|\ge4\phi|A|+8L$ by $e^{-8L}$, since $2(e-1)<4$.
Use this for the sets $A_i^{\rm low}=\{v\in A_i:z_v\le1/4\}$
and all differences $A_i\setminus A_j$. The total failure probability
is at most $(n+1)^2e^{-8L}<1$ by Lemma~\ref{L5.1}(a).
Fix an outcome for which, simultaneously for all $i,j$,
\[
 \operatorname{sur}_i>0,\qquad
 |Y\cap A_i^{\rm low}|\le4\phi\ell_i+8L,\qquad
 |Y\cap(A_i\setminus A_j)|\le4\phi|A_i\setminus A_j|+8L .
\]

\emph{Choosing the cycle.}
As $\operatorname{def}_y(Y)\ge0$, the positive surpluses imply
$Y\ne\varnothing$ and
$\delta^+(D[Y])>\operatorname{def}_y(Y)=y(Y)-\kappa\Lambda_y(Y)$.
The minimum out-degree is a positive integer and $y_v\in[0,1]$, so
Lemma~\ref{L4.1} rules out feasibility of $y$ on $D[Y]$. Choose a cycle
$C$ there with $y(C)<2$. Then $z(C)\le2y(C)<4<z(S)$, proving (a).
Part (c) follows from $V(C)\subseteq Y$.

Fewer than $16$ vertices of $C$ have $z_v>1/4$, so for each row
\[
 |A_i\cap V(C)|\le4\phi\ell_i+8L+16
       \le100KL\left(1+\frac{\ell_i}{T+\Lambda}\right).
\]
We may therefore apply Lemma~\ref{L6.3}. At most one vertex of $C$
has $y_v=1$. If there is such a vertex, the loss from truncating its price is at most
$\vartheta^+$, since $z_v+\varepsilon z_v(1-z_v)\le1$.
Thus $(1+\vartheta)z(C)+\varepsilon\Lambda_z(C)
\le y(C)+\vartheta^+<2+\vartheta^+$. Since $0<1+\vartheta\le2$,
\[
 F(S)-F(S')\le z(C)+\frac{\varepsilon}{2}\Lambda_z(C)
 \le\frac{(1+\vartheta)z(C)+\varepsilon\Lambda_z(C)}{1+\vartheta}
 <\frac{2+\vartheta^+}{1+\vartheta}.
\]
This last ratio is at most $2$ for $\vartheta\ge0$. Otherwise it equals
$2+2|\vartheta|/(1-|\vartheta|)\le2+4T/r(S)$, proving (b).

Finally suppose $z(S)\le d$ and $\Lambda\ge R/100$.
Since $T\le\varepsilon R/200$, we have
$\vartheta\ge\varepsilon R/(200d)>0$. The ratio in (b) is then
$2-\vartheta/(1+\vartheta)\le2-\vartheta/2<2-\sigma$.
In (c) use $\phi\le100KL/R$ to obtain the other assertion of (d).
\end{proof}

\begin{proposition}\label{P6.5}
Every nonempty digraph $D$ with at most $n=d^3$ vertices satisfies
$\delta^+(D)\le2\nu(D)+B$.
\end{proposition}

\begin{proof}
Write $\mathcal H_j=\sum_{i=1}^j1/i$, with $\mathcal H_0=0$. We prove by induction on
$|S|$ that for every nonempty $S\subseteq V(D)$,
\[
 F(S)\le2j+2T(1+\mathcal H_j),\qquad j=\nu(D[S]).
\]
If $r(S)\le2j+2T$, this follows from Lemma~\ref{L6.1}(a), covering
in particular $|S|=1$. Otherwise Lemma~\ref{L6.4} gives a cycle $C$
and a nonempty $S'=S\setminus V(C)$ with
$F(S)-F(S')<2+4T/r(S)$. Thus $j\ge1$, $4T/r(S)<2T/j$, and
$\nu(D[S'])\le j-1$ since we may add $C$ to any packing in $D[S']$.
The proposed bound is increasing in $j$, so induction gives
\[
 F(S)<2(j-1)+2T(1+\mathcal H_{j-1})+2+2T/j=2j+2T(1+\mathcal H_j).
\]
For $S=V(D)$ we have $r(S)=\delta^+(D)$ and
$\mathcal H_j\le1+\log n\le1+0.3L$. By Lemma~\ref{L6.1}(a),
\[
 \delta^+(D)\le F(V(D))+TL
 \le2\nu(D)+2T(2+0.3L)+TL\le2\nu(D)+B.\qedhere
\]
\end{proof}

\section{Deleting cycles and the first set of roots}\label{s7}

We return to the digraph $G$ of Section~\ref{s5}. Throughout this
section $D=G$ in the definitions of Section~\ref{s6}. In particular,
$A_i(S)=N_G^+(i)\cap S$ for every $i\in V(G)$.

\subsection{The deletion process}

For $\varnothing\ne S\subseteq V(G)$, a cycle $C$ of $G[S]$ is
\emph{admissible} if $S'=S\setminus V(C)$ is nonempty and
\begin{enumerate}[label=\textup{(D\arabic*)}]
\item $F(S)-F(S')\le2-\sigma$,
\item $|V(C)\cap(A_i(S)\setminus A_j(S))|
 \le10^4KL(1+|A_i(S)\setminus A_j(S)|/R)$ for all $i,j\in V(G)$.
\end{enumerate}
Starting with $S_0=V(G)$, choose any admissible cycle $C_j$ in
$G[S_{j-1}]$ and put $S_j=S_{j-1}\setminus V(C_j)$ whenever this is
possible. The process ends after some $J\ge0$ steps with a nonempty set
$S=S_J$ admitting no such cycle. The sets $S,V(C_1),\ldots,V(C_J)$
partition $V(G)$. We will use (D1) to bound $J$ and (D2) to compare
pairs of rows chosen only after the deletions have ended.

Put $r=r(S)$. Fix a minimiser $\pi$ of $\mathcal F_S$ with prices $z$
and put $\Lambda=\Lambda_z(S)$. Define the first set of \emph{roots}
$P_0$ and two sets of vertices of smaller price by
\[
 P_0=\{v\in S:z_v\ge1/2\},\qquad X_0=S\setminus P_0,\qquad
 X_1=\{v\in S:z_v\le1/16\}.
\]
Write $m_0=|P_0|$ and $a_i^0=|N_G^+(i)\cap X_0|$ for every $i\in V(G)$.

\begin{lemma}\label{L7.1}
The final set satisfies the following bounds.
\begin{enumerate}[label=\textup{(\alph*)}]
\item $J\le10^{14}Bd/R$, $|r-(d-2J)|\le B$ and $r\ge0.99d$.
\item $\Lambda<R/100$.
\item $z(X_0)+\sum_{v\in P_0}(1-z_v)<R/50$ and $|X_0\setminus X_1|\le R$.
\item $|m_0-(d-2J)|\le R$ and $m_0\ge0.99d$.
\item Every $i\in V(G)$ hits at least $m_0-R-B-a_i^0$ vertices of $P_0$.
\end{enumerate}
\end{lemma}

\begin{proof}
(a) By Lemma~\ref{L6.1}(a), $F(V(G))\ge d-TL$. Sum (D1) over the
deletions. Since the minimum defining $r$ includes every vertex of $S$,
we have $r\le\delta^+(G[S])$. Proposition~\ref{P6.5} and
$\nu(G[S])+J\le\nu(G)\le(d-1)/2$ give
\[
 d-TL-(2-\sigma)J\le F(S)\le r\le\delta^+(G[S])
 \le2\nu(G[S])+B\le d-2J+B .
\]
Thus $J\le(B+TL)/\sigma\le2B/\sigma\le10^{14}Bd/R$ and
$r\ge d-2J-B$. By Lemma~\ref{L5.1}(c), $2J+R<0.01d$ and $B<R$.

(b) Every row has size at most $d$, so $z(S)\le d$. As $r\ge2T$,
the inequality $\Lambda\ge R/100$ would give an admissible cycle by
Lemma~\ref{L6.4}(a),(d).

(c) The sum equals $\sum_{v\in S}\min\{z_v,1-z_v\}\le2\Lambda$.
Every vertex of $X_0\setminus X_1$ has price greater than $1/16$, so
$|X_0\setminus X_1|\le16z(X_0)<R$.

(d) By (c), $|m_0-z(S)|<R/50$. By Lemma~\ref{L6.1}(d), $r\le z(S)\le
r+3\tau$. Thus $|m_0-(d-2J)|\le R/50+3\tau+B\le R$ and
$m_0\ge d-2J-R\ge0.99d$.

(e) Every row has at least $r\ge d-2J-B\ge m_0-R-B$ elements, of which
exactly $a_i^0$ lie in $X_0$.
\end{proof}

\subsection{Cycles of small price}

Call each $A_i(S)$ and each $A_i(S)\setminus A_j(S)$ a \emph{test}.
There are at most $n+n^2$ tests. Put
\[
 \theta=\frac{100L}{R},\qquad
 \beta_A=\theta(R+|A\cap X_1|)=100L\left(1+\frac{|A\cap X_1|}{R}\right)
 \quad\text{for each test }A.
\]

\begin{lemma}\label{L7.2}
No cycle $C$ in $G[S]$ satisfies both $z(C)\le3/2$ and
$|V(C)\cap A|\le100\beta_A$ for every test $A$.
\end{lemma}

\begin{proof}
Suppose that $C$ satisfies both bounds. Since $z(C)<z(S)$, deleting
$C$ leaves a nonempty set. For a row difference $A$ the bound
$100\beta_A\le10^4L(1+|A|/R)$ gives (D2). For $A=A_i(S)$ we have
$|A\cap X_1|\le\ell_i$ in the notation of Lemma~\ref{L6.1}, and
$T+\Lambda<R$ by Lemma~\ref{L7.1}(b). Hence
\[
 100\beta_A\le10^4L(1+\ell_i/R)
 \le100KL\left(1+\frac{\ell_i}{T+\Lambda}\right).
\]
By Lemma~\ref{L6.3} the drop in potential is at most
$z(C)+\frac{\varepsilon}{2}\Lambda_z(C)
\le(1+\varepsilon/2)3/2<2-\sigma$. This proves (D1), contradicting
the stopping rule.
\end{proof}

\begin{lemma}\label{L7.3}
Let $v\in S$ and $W\subseteq X_1$. There is a path $Q$ starting at
$v$ with the following properties.
\begin{enumerate}[label=\textup{(\alph*)}]
\item All vertices after $v$ lie in $W$ and have total price at most $1/8$.
\item For every test $A$, at most $8\beta_A$ vertices after $v$ lie in $A$.
\item The last vertex of $Q$ has at most $82R$ out-neighbours in $W$.
\end{enumerate}
\end{lemma}

\begin{proof}
Include each vertex of $W$ in $Y$ independently with probability
$\theta$. We may choose $Y$ satisfying all three conditions below.
\begin{enumerate}[label=\textup{(\roman*)}]
\item $z(Y)\le4\theta R$.
\item $|Y\cap A|\le8\beta_A$ for every test $A$.
\item $|Y\cap A_i(S)|\ge\theta|W\cap A_i(S)|/2$ whenever
$|W\cap A_i(S)|\ge R$.
\end{enumerate}
Indeed, $\mathbb E z(Y)=\theta z(W)\le\theta R/50$ by
Lemma~\ref{L7.1}(c), so Markov's inequality bounds the probability of
failure in (i) by $1/200$. For (ii) the mean for a test $A$ is at most
$\theta|A\cap X_1|\le\beta_A$. Lemma~\ref{L2.7}(c) gives failure
probability at most $e^{-6\beta_A}\le e^{-600L}$ per test. In (iii)
the relevant means are at least $\theta R=100L$, so
Lemma~\ref{L2.7}(a) with $\delta=1/2$ gives a bound of $e^{-12L}$
per row. The sum $1/200+(n^2+n)e^{-600L}+ne^{-12L}$ is less than one.

In $G_v=G[Y\cup\{v\}]$ give each arc $xy$ length $z_y$, so that a path
from $v$ has length equal to the total price of its vertices after $v$.
Write $\operatorname{dist}(x)$ for the distance from $v$ in $G_v$,
taking value $\infty$ if $x$ is unreachable. Let $B_\xi$ be the set
of vertices at distance at most $\xi$, and let $\partial B_\xi$ be its
out-neighbours in $G_v$ outside $B_\xi$. For $x\in\partial B_\xi$,
we have $x\in Y$ and $\xi<\operatorname{dist}(x)\le\xi+z_x$.
Thus the set of radii for which $x$ belongs to the boundary has measure
at most $z_x$. It follows that
\[
 \int_0^{1/8}|\partial B_\xi|\,d\xi\le z(Y).
\]
Choose $\xi\in[0,1/8]$ with $|\partial B_\xi|\le8z(Y)$.

Set $r'=\delta^+(G[B_\xi])$. Every cycle in this ball meets each test
$A$ in at most $8\beta_A+1\le100\beta_A$ vertices, by (ii). Its price
is therefore greater than $3/2$ by Lemma~\ref{L7.2}. Thus $2z$ is
feasible on $G[B_\xi]$. If $r'\ge1$, Theorem~\ref{Th3.1} gives
$r'+1\le2z(B_\xi)\le2z(Y)+2$. In either case a vertex $u$ of minimum
out-degree in the ball has at most $2z(Y)+2$ out-neighbours there.
Every out-neighbour of $u$ in $Y$ belongs to the ball or its boundary,
so their number is at most $10z(Y)+2\le40\theta R+2$. By (iii),
\[
 |N_G^+(u)\cap W|\le\max\{R,\,2(40\theta R+2)/\theta\}\le82R.
\]
A shortest path in $G_v$ from $v$ to $u$ has length at most $1/8$,
and (ii) gives the required test bounds.
\end{proof}

\subsection{Two systems of paths}

\begin{lemma}\label{L7.4}
There are disjoint sets $Y_1,Y_2\subseteq X_1$ satisfying the following.
\begin{enumerate}[label=\textup{(\alph*)}]
\item For $i\in V(G)$ with $a_i^0\ge1000R$ and $j\in\{1,2\}$,
\[
 a_i^0/64\le|N_G^+(i)\cap Y_j|\le a_i^0/8.
\]
\item There are pairwise disjoint paths $Q_q$, $q\in P_0$, starting at
$q$ with all other vertices in $Y_1$ and last vertex $v_q$ satisfying
$a_{v_q}^0\le10^5R$.
\item For any set $A$ of $\ell\ge1$ vertices of $V(G)\setminus S$,
there are pairwise disjoint paths $Q'_w$, $w\in A$, starting at $w$
with all other vertices in $Y_2$ and last vertex $e_w$ satisfying
$a_{e_w}^0\le10^5(R+\ell)$.
\end{enumerate}
\end{lemma}

\begin{proof}
(a) Independently for each vertex of $X_1$, put it in $Y_1$ with
probability $1/16$, in $Y_2$ with probability $1/16$, and in neither
set otherwise. If $a_i^0\ge1000R$, then by Lemma~\ref{L7.1}(c) the
number of out-neighbours of $i$ in $X_1$ is between $0.99a_i^0$ and
$a_i^0$. The mean in either sample thus lies between $0.99a_i^0/16$
and $a_i^0/16$. By Lemma~\ref{L2.7}(a),(b), with deviations $1/2$
and $1$ respectively, failure of the lower bound has probability at most
$e^{-0.99a_i^0/128}$ and failure of the upper bound at most
$e^{-a_i^0/48}$. As $4ne^{-7R}<1$, fix sets satisfying (a).

(b) Apply Lemma~\ref{L2.2} with $P=P_0$, $Y=Y_1$, $a=82R$, $b=100R$
and $E=\{x\in P_0\cup Y_1:a_x^0\le10^5R\}$.
For $q\in P_0$ and $x\in Y_1$, put $q\sim x$ if there is a path from
$q$ to $x$ whose vertices after $q$ lie in $X_1$, have total price at
most $1/4$ and meet each test $A$ in at most $25\beta_A$ vertices.

Fix $x\in Y_1$ and use Lemma~\ref{L7.3} from $x$ with $W=X_1$. The
last vertex $u$ of the resulting path has $a_u^0\le82R+R=83R$ by
Lemma~\ref{L7.1}(c), so it misses at most $R+B+83R\le100R$ roots by
Lemma~\ref{L7.1}(e). It misses every $q$ related to $x$. Indeed, if $u$
hits such a $q$, concatenate a witnessing path from $q$ to $x$, the
path from $x$ to $u$ and the arc $uq$. Even if the paths intersect
elsewhere, this positive closed walk contains a cycle $C$. Its price is
at most $1+1/4+1/8<3/2$ and it meets each test $A$ in at most
$1+25\beta_A+8\beta_A\le100\beta_A$ vertices. This contradicts
Lemma~\ref{L7.2}. Hence at most $b$ roots are related to each $x$.

Every $x\in(P_0\cup Y_1)\setminus E$ has more than
$10^5R/64>182R$ out-neighbours in $Y_1$ by (a). For $q\in P_0\setminus
E$ and $W\subseteq Y_1$ take the path of Lemma~\ref{L7.3}
from $q$ with last vertex $w$. The vertex $w$ has at most $82R$ out-neighbours
in $W$. If $w$ hits $x\in Y_1\setminus W$, appending $wx$
gives a path, since $x$ is new. Its vertices after $q$ have total
price at most $1/8+1/16$ and meet each test in at most $8\beta_A+1$
vertices. Thus $q\sim x$, verifying the remaining hypothesis of
Lemma~\ref{L2.2}.

(c) Use Lemma~\ref{L2.3} with $P=A$, $Y=Y_2$, $a=82R$, $b=\ell$ and
$E=\{x\in A\cup Y_2:a_x^0\le10^5(R+\ell)\}$.
By (a) every vertex of $(A\cup Y_2)\setminus E$ has more than
$10^5(R+\ell)/64>82R+\ell$ out-neighbours in $Y_2$. For nonempty
$W\subseteq Y_2$, applying Lemma~\ref{L7.3} from any $x\in W$ gives
an end in $W$ with at most $82R$ out-neighbours there. Thus
$\delta^+(G[W])\le82R$. Finally, at most $\ell$ sources can reach
any vertex because $|A|=\ell$. This proves (c).
\end{proof}

\section{Further roots on the deleted cycles}\label{s8}

Fix $Y_1,Y_2$ and the paths $Q_q$ with ends $v_q$ as in
Lemma~\ref{L7.4}. The set $P_0$ has about $d-2J$ vertices. Our aim is
to recover about $2J$ more roots on $C_1,\ldots,C_J$. Put
\[
 g=10^6R,\qquad g_0=10^{14}R.
\]
A root $q\in P_0$ \emph{touches} a set if $v_q$ hits a vertex of the
set. We also say that $q$ touches a vertex $w$ if $v_q$ hits $w$.

By Lemmas~\ref{L7.1}(e) and~\ref{L7.4}(b), $v_q$ misses at most
$R+B+10^5R$ vertices of $P_0$. Even after excluding $q$ itself, $v_q$
hits at least $|P''|-2\cdot10^5R$ vertices of $P''\setminus\{q\}$ for
every $P''\subseteq P_0$ containing $q$. Thus Lemma~\ref{L2.4}(a),(b)
gives the following property.
\begin{enumerate}[label=\textup{(Q)}]
\item For any $P''\subseteq P_0$, there are pairwise disjoint cycles
covering all but at most $4\cdot10^5R$ vertices of $P''$, each with
vertex set $V(Q_p)\cup V(Q_q)$ for distinct $p,q\in P''$.
\end{enumerate}

\subsection{Marks}

For each $1\le i\le J$ list the vertices of $C_i$ in cyclic order starting at an
arbitrary vertex. A \emph{segment} is a nonempty interval of this list.
If an initial segment is touched by at least $g_0$ distinct roots, take
the shortest such segment, mark its last vertex and remove the segment
from the list. Repeat on the remaining list until there is no such
initial segment. Call the removed segments \emph{marked segments}.
Let $b_i$ be their number on $C_i$ and let $\mathcal M$ be the set of
all marked vertices. By minimality, deleting the last vertex from a
marked segment leaves a set touched by fewer than $g_0$ roots. The same
bound holds for the final list by the stopping rule. In particular,
\begin{enumerate}[label=\textup{(M)}]
\item $V(C_i)\setminus\mathcal M$ is the union of at most $b_i+1$ sets,
each touched by fewer than $g_0$ roots.
\end{enumerate}

\begin{lemma}\label{L8.1}
We have $\sum_{i=1}^J\max\{b_i-2,0\}<g$. Consequently
$|\mathcal M|<2J+g$ and $b_i\le g+1$ for each $i$.
\end{lemma}

\begin{proof}
Suppose the sum is at least $g$. Choose a set $J_0$ of indices and
integers $1\le s_i\le b_i-2$ for $i\in J_0$ with
$\sum_{i\in J_0}s_i=g$. This is possible by taking units from the
positive summands until $g$ units have been taken. Put $j=|J_0|\le g$.
Select $2+s_i$ marked segments on $C_i$ for each $i\in J_0$. These
$\ell=2j+g\le3g$ segments are pairwise disjoint. Index each selected
segment $I_w$ by its last vertex $w$.

Apply Lemma~\ref{L7.4}(c) to these $\ell$ last vertices, which all lie
outside $S$. We obtain disjoint paths $Q'_w$ with ends $e_w$ satisfying
$a_{e_w}^0\le10^5(R+3g)$. By Lemma~\ref{L7.1}(e), $e_w$ misses at most
$R+B+10^5(R+3g)<10^{12}R$ vertices of $P_0$. Choose for each $w$ a
distinct root $q$ touching $I_w$ and hit by $e_w$. A greedy choice is
possible since $g_0>10^{12}R+3g$.

For each such pair choose $c\in I_w$ hit by $v_q$. Follow $Q_q$, take
the arc $v_qc$, follow the segment from $c$ to $w$, follow $Q'_w$ and
return by $e_wq$. These paths form a cycle even if $c=w$ or one of
the paths is trivial. Indeed, $Q_q$ lies in $\{q\}\cup Y_1$, the segment
lies outside $S$, and the vertices after $w$ on $Q'_w$ lie in $Y_2$.
The disjointness within each path system and of the selected segments
shows that the $\ell$ cycles are disjoint. We retain the other $J-j$
deleted cycles and apply (Q) to the unused $m_0-\ell$ roots. The cycles
from (Q) avoid the selected paths by disjointness and lie entirely in
$S$. Hence Lemma~\ref{L7.1}(d) gives
\begin{align*}
 2\nu(G)&\ge2(J-j)+2\ell+m_0-\ell-4\cdot10^5R\\
        &=2J+g+m_0-4\cdot10^5R\ge d+g-R-4\cdot10^5R>d,
\end{align*}
a contradiction. Now $|\mathcal M|=\sum_i b_i<2J+g$, and the
integrality of $g$ and $b_i$ gives $b_i\le g+1$.
\end{proof}

\subsection{Comparing rows}

For $q\in P_0$ and $1\le i\le J$ define
\[
 n_{q,i}=|N_G^+(v_q)\cap(V(C_i)\setminus\mathcal M)|.
\]
Call $q$ \emph{good} if $n_{q,i}>0$ for at most $10^{33}B$ indices $i$.
The next lemma converts this bound on the number of indices into a bound
on the total number of unmarked vertices hit.

\begin{lemma}\label{L8.2}
The following hold.
\begin{enumerate}[label=\textup{(\alph*)}]
\item For each $i$, fewer than $d/100$ roots $q$ satisfy $n_{q,i}>0$.
\item Fewer than $d/1000$ roots are not good.
\item For every good root $q$ we have $\sum_{i=1}^J n_{q,i}<R$.
\item $d-(10^5+1)R\le|P_0\cup\mathcal M|\le d+R+g$, and for every good
root $q$ the vertex $v_q$ misses fewer than $2\cdot10^6R$ vertices of
$P_0\cup\mathcal M$.
\end{enumerate}
\end{lemma}

\begin{proof}
(a) Such a root touches at least one of the sets in (M). Hence there
are at most $(b_i+1)g_0\le(g+2)g_0<d/100$ such roots by
Lemmas~\ref{L8.1} and~\ref{L5.1}(c).

(b) Summing this bound gives at most
\[
 g_0\sum_{i=1}^J(b_i+1)=g_0(|\mathcal M|+J)<g_0(3J+g)<10^{30}Bd
\]
pairs $(q,i)$ with $n_{q,i}>0$, since $J\le10^{14}Bd/R$ and
$g_0g<d$. Each root that is not good contributes more than $10^{33}B$
pairs, proving (b).

(c) Write $U_0=P_0\cup\mathcal M$. Since $m_0\ge0.99d$, there is a good
root by (b), so we may put
\[
 \chi=\max_{q\ {\rm good}}\sum_{i=1}^J n_{q,i}.
\]
For a good root $q$, the out-neighbours of $v_q$ outside $U_0$ consist
of at most $10^5R$ vertices in $X_0$ and at most $\chi$ unmarked
vertices of deleted cycles. Thus $v_q$ hits at least $d-10^5R-\chi$
vertices in $U_0$. Also
$|U_0|=m_0+|\mathcal M|<d+R+g$ by Lemmas~\ref{L7.1}(d) and~\ref{L8.1}.
It follows that $v_q$ misses fewer than $R+g+10^5R+\chi$ vertices of
$U_0$. For two good roots $q,q'$ every vertex in their row difference
either lies outside $U_0$ and is hit by $v_q$, or lies in $U_0$ and is
missed by $v_{q'}$. This gives
\[
 |N_G^+(v_q)\setminus N_G^+(v_{q'})|
 \le(10^5R+\chi)+(R+g+10^5R+\chi)\le2\cdot10^6R+2\chi.
\]

Fix $i$. By (a),(b) and $m_0\ge0.99d$, we can choose a good $q_i$
with $n_{q_i,i}=0$. Each unmarked vertex of $C_i$ hit by $v_q$ is
missed by $v_{q_i}$. Since $V(C_i)\subseteq S_{i-1}$, these vertices
all belong to
\[
 A_{v_q}(S_{i-1})\setminus A_{v_{q_i}}(S_{i-1})
 \subseteq N_G^+(v_q)\setminus N_G^+(v_{q_i}).
\]
Condition (D2) was imposed on every ordered pair of rows at the time
$C_i$ was deleted. We may therefore use it for this pair, even though
$q$ and $q_i$ were chosen later. For every good $q$,
\[
 n_{q,i}\le10^4KL\left(1+2\cdot10^6+\frac{2\chi}{R}\right).
\]
Take a good root attaining $\chi$ and sum only over its at most
$10^{33}B$ positive terms. Using $K=10^{17}$ and
$10^{70}BL\le R$ from Lemma~\ref{L5.1}(b), we get
\[
 \chi\le10^{54}BL\left(1+2\cdot10^6+\frac{2\chi}{R}\right)
       \le10^{-9}R+2\cdot10^{-16}\chi .
\]
This implies $\chi<R$.

(d) Substituting $\chi<R$ in the estimates in (c), for each good $q$ the vertex $v_q$
hits more than $d-(10^5+1)R$ vertices of $U_0$ and misses fewer than
$R+g+10^5R+R<2\cdot10^6R$ of them. This gives the lower bound on
$|U_0|$, and we already proved the upper bound.
\end{proof}

\subsection{The enlarged set of roots}

Let $\mathcal M_*$ consist of the marked vertices touched by at least
$4m_0/5$ roots and set $P_*=P_0\cup\mathcal M_*$. When $\mathcal M_*$
is nonempty, apply Lemma~\ref{L7.4}(c) with $A=\mathcal M_*$ to obtain
paths $Q'_w$ with ends $e_w$. Let
\[
 D_*=\bigcup_{q\in P_0}\big(V(Q_q)\setminus\{q\}\big)
     \ \cup\!
     \bigcup_{w\in\mathcal M_*}\big(V(Q'_w)\setminus\{w\}\big).
\]
These paths are pairwise disjoint, $D_*\subseteq Y_1\cup Y_2$ and
$D_*\cap P_*=\varnothing$.

\begin{lemma}\label{L8.3}
The enlarged set and its paths have the following properties.
\begin{enumerate}[label=\textup{(\alph*)}]
\item $\big||P_*|-d\big|\le10^8R$.
\item $|\mathcal M_*|<10^{-12}d$, and each $e_w$ for $w\in\mathcal M_*$
misses fewer than $m_0/100$ vertices of $P_0$.
\item $|N_G^+(v)\cap D_*|\le1000R+a_v^0/4$ for every $v\in V(G)$.
\end{enumerate}
\end{lemma}

\begin{proof}
(a) Every $w\in\mathcal M\setminus\mathcal M_*$ is missed by $v_q$
for more than $m_0/5-d/1000>m_0/6$ good roots $q$, by
Lemma~\ref{L8.2}(b). For each good root, fewer than $2\cdot10^6R$
marks are missed by Lemma~\ref{L8.2}(d). Counting the missed pairs gives
\[
 |\mathcal M\setminus\mathcal M_*|\,m_0/6
 \le m_0\cdot2\cdot10^6R,
\]
so fewer than $2\cdot10^7R$ marks were discarded. The bounds on
$|P_0\cup\mathcal M|$ in Lemma~\ref{L8.2}(d) imply (a).

(b) Lemmas~\ref{L8.1}, \ref{L7.1}(a) and~\ref{L5.1}(c) give
$|\mathcal M_*|\le|\mathcal M|<2J+g<10^{-12}d$.
By Lemmas~\ref{L7.4}(c) and~\ref{L7.1}(e), the number of roots in
$P_0$ missed by $e_w$ is at most
$R+B+10^5(R+|\mathcal M_*|)<m_0/100$.

(c) If $a_v^0\ge1000R$, Lemma~\ref{L7.4}(a) bounds the number of hits
in each $Y_j$ by $a_v^0/8$. Otherwise use $D_*\subseteq X_0$.
\end{proof}

\begin{proposition}\label{P8.4}
The digraph $G-D_*$ does not contain $10^9R$ pairwise disjoint cycles
each containing at most one vertex of $P_*$.
\end{proposition}

\begin{proof}
Suppose $\ell=10^9R$ such cycles exist, and let $P^\circ$ consist of
the vertices of $P_*$ on them. Thus $|P^\circ|\le\ell$. For each
$w\in\mathcal M_*\setminus P^\circ$, choose a distinct
$q(w)\in P_0\setminus P^\circ$ such that $v_{q(w)}$ hits $w$ and $e_w$
hits $q(w)$. By the definition of $\mathcal M_*$ and Lemma~\ref{L8.3}(b)
there are at least
\[
 4m_0/5-m_0/100-\ell-|\mathcal M_*|>0
\]
choices at every step. For $q=q(w)$ close $Q_q$ and $Q'_w$ into a cycle
using the arcs $v_qw$ and $e_wq$. Apply (Q) to the remaining unused
roots in $P_0\setminus P^\circ$.

These additional cycles are pairwise disjoint because the underlying
paths are disjoint. Each uses exactly two roots of $P_*\setminus P^\circ$
and has every other vertex in $D_*$. Thus they avoid the given cycles
and cover all but at most $4\cdot10^5R$ roots of $P_*\setminus P^\circ$.
By Lemma~\ref{L8.3}(a),
\[
 2\nu(G)\ge2\ell+|P_*|-|P^\circ|-4\cdot10^5R
 \ge d+\ell-10^8R-4\cdot10^5R>d,
\]
a contradiction.
\end{proof}

\section{Separating the roots}\label{s9}

Given a digraph $D$ and a set $P$ of roots, call $X=V(D)\setminus P$
the \emph{exterior}. A root $p$ is an \emph{origin} of $x\in X$ if
there is a path from $p$ to $x$ whose vertices other than $p$ all lie
in $X$. A \emph{one-root cycle} is a cycle containing exactly one root.

We shall apply the following lemma twice. The lemma deletes a small
set $Z$ to limit the number of origins of each exterior vertex. When
we restore $Z$ and make its vertices roots, only vertices of $Z$
can become new origins.

\begin{lemma}\label{L9.1}
Let $D$ be a digraph on at most $n$ vertices with root set $P$ and
exterior $X$. Let $a,c\ge 0$ and $b\ge 1$ be integers. Suppose that
\begin{enumerate}[label=\textup{(\roman*)}]
\item $D$ contains no $c+1$ pairwise disjoint one-root cycles,
\item $\delta^+(D[Y])\le a$ for every nonempty $Y\subseteq X$, and
\item every exterior vertex with at most $a+4(c+1)$ out-neighbours
in $X$ misses at most $b$ roots.
\end{enumerate}
Then there is a set $Z\subseteq V(D)$ with $|Z|\le 69bcL$ such that,
in $D-Z$ with roots $P\setminus Z$, every exterior vertex has fewer
than $4b$ origins and there is no one-root cycle.
\end{lemma}

\begin{proof}
Put $\ell=4(c+1)$ and let $W$ consist of the vertices of $X$ with
at most $a+\ell$ out-neighbours in $X$.

\emph{Step 1. Fans to $W$.}
For every $v\in X\setminus W$ there is a $(v,W)$-fan of size $\ell$
in $D[X]$. Otherwise, by Lemma~\ref{L2.1}(b), a set
$Z_v\subseteq X\setminus\{v\}$ of fewer than $\ell$ vertices meets
every path from $v$ to $W$ in $D[X]$. Let $Y$ be the set reachable
from $v$ in $D[X]-Z_v$. Then $v\in Y$ and $Y\cap W=\varnothing$.
Each vertex of $Y$ has more than $a+\ell$ out-neighbours in $X$,
all in $Y\cup Z_v$, and hence more than $a$ in $Y$, contrary to (ii).

For each $v\in X\setminus W$ fix such a fan and denote its ends by
$w_1(v),\ldots,w_\ell(v)$. For $v\in W$ put $w_i(v)=v$ for all $i$.
Let $N_v$ consist of the roots missed by $w_i(v)$ for more than
$\ell/4$ indices $i$. By (iii) there are at most $b\ell$ pairs
$(p,i)$ with $p$ a root missed by $w_i(v)$, so $|N_v|<4b$.

\emph{Step 2. Sampling the roots.}
Choose $N=\lceil64bL\rceil$ independent random subsets
$\Phi_1,\ldots,\Phi_N$ of $P$, including each root independently
with probability $1/(8b)$ in each set. For $v\in X$ and
$p\in P\setminus N_v$, call $\Phi_j$ good for $(v,p)$ if it contains
$p$ and more than $\ell/4$ of the $w_i(v)$, counted with multiplicity,
hit every root in $\Phi_j$.

Condition on $p\in\Phi_j$. At most $\ell/4$ indices $i$ have $w_i(v)$
missing $p$. For each remaining index the probability that $w_i(v)$
misses some root in $\Phi_j$ is at most $b/(8b)=1/8$. Thus the
expected number of indices for which $w_i(v)$ misses a root in
$\Phi_j$ is at most
$3\ell/8$. By Markov's inequality this number is less than $3\ell/4$
with probability at least $1/2$. Consequently the unconditional
probability that $\Phi_j$ is good for $(v,p)$ is at least $1/(16b)$.
The probability that some pair has no good set is at most
\[
 n^2\exp\bigl(-N/(16b)\bigr)\le n^2e^{-4L}<1
\]
by Lemma~\ref{L5.1}(a). Fix sets for which every such pair has a good set.

\emph{Step 3. Separators.}
Delete all arcs entering roots to obtain $D^-$. For each $j$ let
$W_j$ be the set of vertices of $W$ that hit every root in $\Phi_j$.
A linkage of size $c+1$ from $\Phi_j$ to $W_j$ in $D^-$ would yield
$c+1$ disjoint one-root cycles in $D$, since the last vertex of
each path hits its first vertex and all vertices after the first
are exterior. By (i) and Lemma~\ref{L2.1}(a), some set $Z^{(j)}$
of at most $c$ vertices separates $\Phi_j$ from $W_j$ in $D^-$.
Put $Z_0=\bigcup_{j=1}^N Z^{(j)}$, so $|Z_0|\le cN$.

\emph{Step 4. Bounding the origins.}
In $D-Z_0$ with roots $P\setminus Z_0$, every origin of
$v\in X\setminus Z_0$ belongs to $N_v$. Indeed, suppose that a path
$Q$ witnesses an origin $p\notin N_v$, and choose $j$ for which
$\Phi_j$ is good for $(v,p)$. Then $Q$ starts in $\Phi_j$, lies in
$D^-$ and avoids $Z^{(j)}$. If $v\in W$, then $v\in W_j$, already a
contradiction. Otherwise more than $\ell/4=c+1$ paths of the fan
at $v$ end in $W_j$. They are disjoint off $v$, so at least one
avoids $Z^{(j)}$. Appending it to $Q$ gives a walk in $D^-$ from
$\Phi_j$ to $W_j$ avoiding $Z^{(j)}$, and hence a path with the same
properties. This contradicts the choice of $Z^{(j)}$.

\emph{Step 5. Removing one-root cycles.}
Take a maximal family $\mathcal C$ of disjoint one-root cycles of
$D-Z_0$. Each is also a one-root cycle of $D$, so $|\mathcal C|\le c$.
For each $C\in\mathcal C$, let $p_C$ be its root and $x_C$ the
predecessor of $p_C$ on $C$. Enlarge $Z_0$ to $Z$ by adding all
origins of all $x_C$ in $D-Z_0$. Step~4 gives
$|Z|\le cN+4bc\le69bcL$. We have added only roots, so the exterior
is unchanged and the number of origins of each vertex cannot increase.

If a one-root cycle $C'$ with root $p'$ survives in $D-Z$, then
$C'$ meets some $C\in\mathcal C$ by maximality. Since $p_C$ is an
origin of $x_C$, it belongs to $Z$. Thus the intersection contains
an exterior vertex $y$. Follow $C'$ from $p'$ to $y$ and then $C$
from $y$ to $x_C$. All vertices of this walk after $p'$ are exterior,
so $p'$ was an origin of $x_C$ in $D-Z_0$, contrary to $p'\notin Z$.
\end{proof}

\subsection{The first application}

Apply Lemma~\ref{L9.1} to $G-D_*$ with roots $P_*$ and parameters
\[
 c=10^9R,\qquad a=3c,\qquad b=100c.
\]
Proposition~\ref{P8.4} gives (i) and shows that every nonempty set
$Y$ of exterior vertices satisfies $\nu(G[Y])<c$. Thus
$\delta^+(G[Y])\le 2c+B\le a$ by Proposition~\ref{P6.5}, proving (ii).

For (iii), let $x$ be an exterior vertex with at most $a+4(c+1)$
out-neighbours in the exterior. Put $a^*=|N_G^+(x)\setminus P_*|$.
Since $X_0$ is disjoint from $P_*$, we have $a_x^0\le a^*$.
The out-neighbours counted by $a^*$ lie in the exterior or in $D_*$,
so Lemma~\ref{L8.3}(c) gives
\[
 a^*\le a+4(c+1)+1000R+a_x^0/4
 \le 7c+4+1000R+a^*/4.
\]
Hence $a^*<10c$. The vertex $x$ hits $d-a^*$ roots, so it misses
$|P_*|-d+a^*\le 10^8R+10c\le b$ by Lemma~\ref{L8.3}(a).

For the set $Z$ supplied by Lemma~\ref{L9.1}, put
\[
 P=P_*\cup Z,\qquad X=V(G)\setminus P,\qquad
 a_v=|N_G^+(v)\cap X| \quad (v\in V(G)).
\]

\begin{lemma}\label{L9.2}
The following hold.
\begin{enumerate}[label=\textup{(\alph*)}]
\item $|Z|<H/1000$ and $\bigl||P|-d\bigr|<H/100$.
\item Every vertex $v$ with $a_v\ge H$ has at least $2a_v/3$
out-neighbours in $X\setminus D_*$.
\item In $G-D_*$ with roots $P$, every exterior vertex has fewer
than $H/100$ origins.
\item Every nonempty $Y\subseteq X\setminus D_*$ satisfies
$\delta^+(G[Y])\le H$.
\end{enumerate}
\end{lemma}

\begin{proof}
(a) By Lemma~\ref{L5.1}(b),
$|Z|\le69bcL<10^{23}R^2L\le H/1000$.
Now $\bigl||P|-d\bigr|\le10^8R+|Z|<H/100$ by Lemma~\ref{L8.3}(a).

(b) Since $a_v^0\le |N_G^+(v)\setminus P_*|\le a_v+|Z|$,
Lemma~\ref{L8.3}(c) bounds the number of out-neighbours of $v$ in
$D_*$ by $1000R+(a_v+|Z|)/4\le a_v/3$ when $a_v\ge H$.

(c) A path witnessing an origin $p\in P\setminus Z$ avoids $Z$,
as all vertices after $p$ are exterior. Thus $p$ is still an origin
in $G-D_*-Z$ with roots $P_*\setminus Z$. By Lemma~\ref{L9.1} there
are fewer than $4b$ such roots, giving fewer than $4b+|Z|<H/100$
origins in total.

(d) The verification of (ii) above applies to $Y$, giving
$\delta^+(G[Y])\le 2c+B\le H$.
\end{proof}

\section{Twelve systems of paths}\label{s10}

We retain $P$, $X$ and $a_v$ from Section~\ref{s9}. We need paths from
the roots that leave many exterior vertices available for later use.
For each $i\in\mathcal I=\{1,\ldots,12\}$ we choose a sparse sample
$\Sigma_i$ and a denser sample $\Xi_i$. With at most $d^{0.84}$
exceptions, every vertex with $a_v\le1000h$ hits at most two vertices
in the union of the sparse samples. We shall use the denser samples
only for a small set of roots and their partners.

\begin{lemma}\label{L10.1}
There are pairwise disjoint sets $\Sigma_i,\Xi_i\subseteq X\setminus D_*$
for $i\in\mathcal I$ with the following properties.
\begin{enumerate}[label=\textup{(S\arabic*)},ref=S\arabic*]
\item\label{S1} If $a_v\ge H$, then
$a_v/512\le |N_G^+(v)\cap\Xi_i|\le a_v/32$ for every $i\in\mathcal I$.
\item\label{S2} If $a_v\ge H$, then
$|N_G^+(v)\cap\Sigma_i|\le a_v/192$ for every $i\in\mathcal I$.
\item\label{S3} If $a_v\ge t$, then
$|N_G^+(v)\cap\Sigma_i|\ge\rho a_v/4$ for every $i\in\mathcal I$.
\item\label{S4} The set $W_{\mathrm{loss}}$ of vertices $v$ with
$a_v\le1000h$ and at least three out-neighbours in
$\bigcup_{i\in\mathcal I}\Sigma_i$ has size at most $d^{0.84}$.
\end{enumerate}
\end{lemma}

\begin{proof}
Assign each vertex of $X\setminus D_*$ independently to at most one
of the $24$ sets, with probability $1/128$ for each $\Xi_i$ and
$\rho$ for each $\Sigma_i$. This is possible since $\rho\le1/512$.
For $a_v\ge H$, Lemma~\ref{L9.2}(b) gives
\[
 \frac{a_v}{192}\le\mathbb E|N_G^+(v)\cap\Xi_i|\le\frac{a_v}{128},
 \qquad
 \frac{2\rho a_v}{3}\le\mathbb E|N_G^+(v)\cap\Sigma_i|
 \le\frac{a_v}{512}.
\]
For $a_v\ge t$, the second expectation is at least $2H/3$.
Apply Lemma~\ref{L2.7}(a) with $\delta=5/8$ to the lower bounds in
(\ref{S1}) and (\ref{S3}), and Lemma~\ref{L2.7}(b) with $\delta=1$
to the upper bounds in (\ref{S1}) and (\ref{S2}). Each inequality
fails with probability at most $e^{-H/2000}$, so the total failure
probability is at most $48ne^{-H/2000}<1/4$.

For $v$ with $a_v\le1000h$, each out-neighbour in $X\setminus D_*$
belongs to the union of the sparse samples independently with
probability $12\rho$. Taking a union bound over triples and using
$n\rho^3=d^{3/5}$ and Lemma~\ref{L5.1}(d), we obtain
\[
 \mathbb E|W_{\mathrm{loss}}|
 \le n\binom{1000h}{3}(12\rho)^3
 \le (12000h)^3d^{3/5}\le d^{0.84}/4.
\]
Thus (\ref{S4}) fails with probability at most $1/4$ by Markov's
inequality, and all four properties hold with positive probability.
\end{proof}

Fix sets as in Lemma~\ref{L10.1}. Summing the upper bounds in (\ref{S1}) and (\ref{S2})
gives one more property.
\begin{enumerate}[label=\textup{(S\arabic*)},ref=S\arabic*,start=5]
\item\label{S5} If $a_v\ge H$, then at most
$12(1/32+1/192)a_v=7a_v/16$ out-neighbours of $v$ lie in
$\bigcup_{i\in\mathcal I}(\Sigma_i\cup\Xi_i)$.
\end{enumerate}

\begin{lemma}\label{L10.2}
Let $Y$ denote one of the $24$ labelled samples $\Sigma_i,\Xi_i$.
Put $b_Y=t$ for a sparse sample and $b_Y=H$ for a dense sample,
retaining the label even if the sample is empty. There are pairwise disjoint
paths $Q_p^Y$, $p\in P$, each starting at $p$, with all other vertices
in $Y$ and last vertex $u_p^Y$ satisfying $a_{u_p^Y}\le2000b_Y$.
Moreover, $Q_p^Y$ is trivial if $a_p\le2000b_Y$.
\end{lemma}

\begin{proof}
Apply Lemma~\ref{L2.3} to $G$, $P$ and $Y$ with $a=b=H$ and
$E=\{x\in P\cup Y:a_x\le2000b_Y\}$. For $x\in(P\cup Y)\setminus E$,
the number of out-neighbours in $Y$ is at least $a_x/512>3H$ if
$Y=\Xi_i$ by (\ref{S1}), and at least $\rho a_x/4>500\rho t\ge500H$
if $Y=\Sigma_i$ by (\ref{S3}). Lemma~\ref{L9.2}(d) gives
$\delta^+(G[W])\le H$ for every nonempty $W\subseteq Y$. Finally,
any path from $p\in P$ to $x\in Y$ with all vertices after $p$ in
$Y$ witnesses an origin of $x$ in $G-D_*$. By Lemma~\ref{L9.2}(c)
there are fewer than $H/100$ such roots for each $x$.
\end{proof}

Fix one system for each $Y$. Call the paths $Q_p^{\Sigma_i}$
\emph{sparse} and the paths $Q_p^{\Xi_i}$ \emph{dense}. Reciprocal
pairs for $Y$ refer to the paths $Q_p^Y$. Call a root $p$
\emph{exceptional for $Y$} if $u_q^Y$ misses $p$ for more than
$|P|/4$ roots $q\ne p$. We use the following bounds.
\begin{enumerate}[label=\textup{(E\arabic*)},ref=E\arabic*]
\item\label{E1} Each $u_p^Y$ misses fewer than $3000b_Y$ vertices of
$P\setminus\{p\}$.
\item\label{E2} Fewer than $12000b_Y$ roots are exceptional for $Y$.
\item\label{E3} Each root that is not exceptional for $Y$ belongs to
at least $3|P|/4-3000b_Y$ reciprocal pairs for $Y$.
\end{enumerate}
Indeed, $u_p^Y$ hits at least $d-2000b_Y$ roots and
$|P|\le d+H/100$ by Lemma~\ref{L9.2}(a), giving (\ref{E1}).
Counting ordered pairs $(q,p)$ with $q\ne p$ and $u_q^Y$ missing $p$
gives (\ref{E2}). For (\ref{E3}), $u_p^Y$ hits at least
$|P|-3000b_Y$ other roots by the strict inequality in (\ref{E1}),
and at most $|P|/4$ of their ends miss $p$.

For $i\in\mathcal I$ let $L_i$ be the set of roots exceptional for
$\Sigma_i$ but not for $\Xi_i$. Assign to every $p\in L_i$ two
partners, both forming reciprocal pairs with $p$ for $\Xi_i$ and
neither exceptional for $\Sigma_i$. For fixed $i$ require all
$2|L_i|$ partners to be distinct. We can choose them greedily.
Indeed, by (\ref{E3}), Lemma~\ref{L9.2}(a) and Lemma~\ref{L5.1}(e),
each $p$ has at least $3|P|/4-3000H>36000t$ candidates. Fewer than
$12000t$ are exceptional for $\Sigma_i$ by (\ref{E2}), and fewer
than $24000t$ have been chosen already.

Let $\Sigma_i'$ consist of all vertices after the first on the sparse
paths $Q_p^{\Sigma_i}$, $p\in P$. Let $\Xi_i'$ consist of the vertices
after the first on the dense paths $Q_p^{\Xi_i}$ for which $p\in L_i$
or $p$ is a partner of a root in $L_i$.

\begin{lemma}\label{L10.3}
For every $i\in\mathcal I$, the digraph $G-(\Sigma_i'\cup\Xi_i')$
contains no $10^6H$ pairwise disjoint cycles each containing at most
one vertex of $P$.
\end{lemma}

\begin{proof}
Suppose that there are $\ell=10^6H$ such cycles. Let $P^\circ$ be
the set of roots on them, so $|P^\circ|\le\ell$. We pair the remaining
roots in two steps.

First, pair each $p\in L_i\setminus P^\circ$ with a partner outside
$P^\circ$ whenever possible. Since all partners are distinct and lie
outside $L_i$, these pairs are disjoint, and at most $|P^\circ|/2$
roots of $L_i\setminus P^\circ$ lose both partners. By
Lemma~\ref{L2.4}(a) the dense paths of the paired roots give disjoint
cycles whose exterior vertices all lie in $\Xi_i'$.

Second, let $P^\dagger$ consist of the roots outside $P^\circ$ that
are not exceptional for $\Sigma_i$ and have not been chosen as
partners in the first step. By (\ref{E2}),
$|P^\dagger|\ge|P|-\ell-24000t$. By (\ref{E3}), each $p\in P^\dagger$
belongs to at least
\[
 \frac{3|P|}{4}-3000t-\bigl(|P|-|P^\dagger|\bigr)
 =|P^\dagger|-\frac{|P|}{4}-3000t
 \ge \frac{|P^\dagger|}{2}
\]
reciprocal pairs for $\Sigma_i$ within $P^\dagger$. Indeed,
$\ell+30000t\le |P|/2$ by Lemmas~\ref{L5.1}(e) and~\ref{L9.2}(a).
Applying Lemma~\ref{L2.4}(c) and (a) to the sparse paths gives
disjoint cycles covering all but at most one vertex of $P^\dagger$.
Their exterior vertices all lie in $\Sigma_i'$.

The two steps use disjoint sets of roots and disjoint samples, and
all the new cycles avoid the original $\ell$ cycles. Each new cycle
uses exactly two roots. Outside $P^\circ$, the only roots left
uncovered are those losing both partners, those exceptional for both
samples, and at most one vertex of $P^\dagger$. By (\ref{E2}) for
$\Xi_i$ and Lemma~\ref{L9.2}(a),
\[
 2\nu(G)\ge2\ell+|P|-\tfrac32|P^\circ|-12000H-1>d,
\]
a contradiction.
\end{proof}

\subsection{The second application of the separation lemma}

For each $i\in\mathcal I$, apply Lemma~\ref{L9.1} to
$G-(\Sigma_i'\cup\Xi_i')$ with roots $P$ and
\[
 c=10^6H,\qquad a=3c,\qquad b=100c.
\]
Lemma~\ref{L10.3} gives (i) and, together with
Proposition~\ref{P6.5}, also (ii) since $2c+B\le a$. For (iii),
let $x$ be an exterior vertex with at most $a+4(c+1)$ out-neighbours
in the remaining exterior. If $a_x\ge H$, then at least $9a_x/16$
out-neighbours remain there by (\ref{S5}). Hence
$a_x\le2(a+4(c+1))\le16c$, which also holds if $a_x<H$. Thus $x$
misses $|P|-d+a_x\le b$ roots by Lemma~\ref{L9.2}(a).

Let $Z_i$ be the set supplied by Lemma~\ref{L9.1} and put
\[
 Z'=\bigcup_{i\in\mathcal I}Z_i,\qquad
 P'=P\cup Z',\qquad X'=X\setminus Z',\qquad m=|P'|,\qquad s=m-d.
\]
For each $i$ give the vertices of
$D_i=(\Sigma_i'\cup\Xi_i')\setminus Z'$ colour $i$ and put
$G_{-i}=G-D_i$. The vertices of
$X^\circ=X'\setminus\bigcup_{i\in\mathcal I}D_i$ are
\emph{uncoloured}. From now on the roots are $P'$ and the exterior
is $X'$. We use these roots to define origins and one-root cycles
in subdigraphs of $G$. The numbers $a_v$ still count out-neighbours
in $X$.

\begin{lemma}\label{L10.4}
The following hold.
\begin{enumerate}[label=\textup{(\alph*)}]
\item $|Z'|<h/100$ and $|s|+|Z'|<h/10$.
\item Every vertex $v$ with $a_v\ge H$ has at least $a_v/2-|Z'|$
out-neighbours in $X^\circ$.
\item Every vertex $v$ misses at most $s+a_v$ roots.
\end{enumerate}
\end{lemma}

\begin{proof}
(a) By Lemmas~\ref{L9.1} and~\ref{L5.1}(b),
$|Z'|\le12\cdot69\cdot10^{14}H^2L<h/100$. Moreover,
$|s|\le\bigl||P|-d\bigr|+|Z'|<H/100+|Z'|$ by Lemma~\ref{L9.2}(a).

(b) Every vertex in $X\setminus X^\circ$ lies in $Z'$ or in a sample,
so (\ref{S5}) leaves at least $9a_v/16-|Z'|$ out-neighbours in $X^\circ$.

(c) The vertex $v$ hits $d-a_v$ vertices of $P\subseteq P'$, so it
misses at most $m-(d-a_v)=s+a_v$ roots.
\end{proof}

\begin{proposition}\label{P10.5}
For each $i\in\mathcal I$, the following hold in $G_{-i}$.
\begin{enumerate}[label=\textup{(\alph*)}]
\item Every exterior vertex has fewer than $h$ origins.
\item The root of every one-root cycle lies in $Z'$.
\item The digraph $G_{-i}-P'$ contains no $10^6H$ pairwise disjoint cycles.
\end{enumerate}
\end{proposition}

\begin{proof}
Let $Q$ be a path or cycle of $G_{-i}$ with exactly one root $p$.
If $p\notin Z'$, then $Q$ avoids $Z'$ and $D_i$, hence also $\Sigma_i'\cup\Xi_i'$ and $Z_i$.
It therefore lies in $G-(\Sigma_i'\cup\Xi_i')-Z_i$ and has just one
root with respect to $P\setminus Z_i$. By Lemma~\ref{L9.1} there is
no such cycle, proving (b). Applying the same observation to paths
witnessing origins, we get fewer than $4b=4\cdot10^8H$ origins outside
$Z'$ for each exterior vertex. Adding at most $|Z'|$ more gives (a)
by Lemma~\ref{L10.4}(a). Finally, every cycle of $G_{-i}-P'$ avoids
both $P$ and $\Sigma_i'\cup\Xi_i'$, so (c) follows from Lemma~\ref{L10.3}.
\end{proof}
\section{The reserve and the two-origin lemma}\label{s11}

For $I\subseteq\mathcal I$, put
\[
 G_I=G\Bigl[P'\cup X^\circ\cup\bigcup_{i\in I}D_i\Bigr].
\]
An \emph{approach} is a path starting at a root with all subsequent
vertices in $X'$. It may be trivial. Its colours are those of its
vertices. A walk with only its first vertex in $P'$ contains an
approach with the same ends and no additional colours. We shall use
this observation whenever we concatenate paths.

Each approach using at most eleven colours lies in some $G_{-i}$.
Taking the union over the twelve choices of $i$ in
Proposition~\ref{P10.5}(a) gives the following bound.
\begin{itemize}[leftmargin=2.8em]
\item[(O)] For each $x\in X'$, fewer than $12h$ roots have an
approach to $x$ using at most eleven colours.
\end{itemize}

\subsection{The reserve}

If $s>0$, no vertex can hit all $m=d+s$ roots. We set aside $s$
roots that few other roots can reach using at most four colours.

\begin{lemma}\label{L11.1}
There is a set $U\subseteq P'$ of size $\max\{s,0\}$ such that at
most $2000h^3$ roots either belong to $U$ or have a path to $U$
using at most four colours with all inner vertices in $X'$.
\end{lemma}

\begin{proof}
Take $U=\varnothing$ if $s\le0$. Suppose henceforth that $s>0$.

\emph{Step 1. Disjoint approaches.}
Apply Lemma~\ref{L2.3} with roots $P'$, $Y=X^\circ$, $a=b=h$
and target set $E=\{x\in P'\cup X^\circ:a_x\le10h\}$.
Each $x\in (P'\cup X^\circ)\setminus E$ has at least
$a_x/2-|Z'|>4h$ out-neighbours in $X^\circ$ by
Lemma~\ref{L10.4}. For nonempty $W\subseteq X^\circ$,
Propositions~\ref{P10.5}(c) and~\ref{P6.5} give
$\delta^+(G[W])\le 2\cdot10^6H+B\le h$.
An approach using no colours lies in every $G_{-i}$, so
Proposition~\ref{P10.5}(a) bounds the number of possible roots for
each $x\in X^\circ$ by $h$. We thus have pairwise disjoint approaches
$Q_p^\circ$ from all $p\in P'$, using no colours and ending at vertices
$u_p^\circ$ with $a_{u_p^\circ}\le 10h$. By Lemma~\ref{L10.4},
each $u_p^\circ$ misses fewer than $12h$ roots.

\emph{Step 2. Pairing rare roots.}
Call $p$ \emph{rare} if $u_q^\circ$ misses $p$ for more than $m/3$
roots $q\ne p$. Counting the pairs $(q,p)$ shows that fewer than
$36h$ roots are rare. An \emph{arrangement} consists of disjoint
pairs $\{p^*,q\}$, with $p^*$ rare and $q$ nonrare, and an approach
$\widetilde Q_x$ from each $x\in P'$. We may replace $Q_q^\circ$
for each paired nonrare root $q$ by an approach using at most four
colours. For all other roots retain $\widetilde Q_x=Q_x^\circ$.
The approaches must remain pairwise disjoint, and each chosen pair
must be reciprocal for the resulting approaches.

Fix an arrangement with as many pairs as possible. Call all rare
roots and their partners \emph{protected}. There are fewer than $72h$
protected roots.

\emph{Step 3. Choosing $U$.}
At least $s$ rare roots are unpaired. Indeed, let $P''$ be the set
of unprotected roots, so $|P''|>m-72h$. Each $x\in P''$ forms
reciprocal pairs with at least
\[
 |P''|-m/3-12h\ge |P''|/2
\]
other members of $P''$. Here we use that $x$ is nonrare, that
$u_x^\circ$ misses at most $12h-1$ roots, and that the approaches
from $P''$ are unchanged. By Lemma~\ref{L2.4}(c) we can pair all
but at most one member of $P''$. If at most $s-1$ rare roots were
unpaired, these new pairs together with the arrangement would cover
at least $m-s$ roots. Lemma~\ref{L2.4}(a) would give
$2\nu(G)\ge m-s=d$, a contradiction. Choose $U$ to consist of $s$
unpaired rare roots.

\emph{Step 4. Visits.}
Say that $p$ \emph{visits} $x$ if some approach from $p$ using at
most four colours meets $\widetilde Q_x$. When $\widetilde Q_x$ is
trivial, only $x$ visits $x$. Otherwise, following the visiting
approach to an intersection and continuing along $\widetilde Q_x$
gives an approach to its last vertex using at most eight colours.
By (O), fewer than $12h$ roots visit each $x$. Hence fewer than
$72h\cdot12h$ roots visit a protected root, including all protected
roots themselves.

\emph{Step 5. The last intersection.}
Suppose $p$ visits no protected root and has a path as in the
statement to some $p^*\in U$. Delete $p^*$ from this path to obtain
an approach $A$. Let $y$ be the last vertex of $A$ on any of the
current approaches, say on $\widetilde Q_q$. Such a vertex exists
since $p$ itself lies on $\widetilde Q_p$. As $p$ visits $q$, the root
$q$ is unprotected, so $\widetilde Q_q=Q_q^\circ$.

Follow $Q_q^\circ$ to $y$ and then the rest of $A$. By the choice of
$y$, the suffix after $y$ avoids every current approach. Thus we have
a replacement for $q$ using at most four colours whose end hits $p^*$.
If $u_{p^*}^\circ$ hit $q$, we could add the pair $\{p^*,q\}$,
contradicting maximality. For each $p^*\in U$ there are therefore
fewer than $12h$ choices for $q$, and for each $q$ fewer than $12h$
choices for $p$ by Step~4. Since $s<h/10$, the total number of roots
in the statement is at most
$72h\cdot12h+s(12h)^2\le2000h^3$.
\end{proof}

Fix such a set $U$, called the \emph{reserve}, and put
\[
 \mathcal O=P'\setminus(U\cup Z')\subseteq P.
 \qquad\text{Then}\qquad
 m-|U|=d+s-\max\{s,0\}\le d.
\]

\subsection{Owners and usable roots}

A sparse path $Q_p^{\Sigma_i}$ is \emph{intact} if $p\in\mathcal O$
and it avoids $Z'$. For an intact nontrivial path let $\Pi_p^i$ be
the path obtained by deleting $p$. Its vertices have colour $i$,
its first vertex is hit by $p$, and its last vertex $u$ satisfies
$a_u\le2000t$. We call $p$ the \emph{owner} of $\Pi_p^i$ and all
its vertices. The paths $\Pi_p^i$ are pairwise disjoint, since the
sparse samples are disjoint and the paths within each sample are
disjoint. A root $p\in\mathcal O$ is \emph{active} if $a_p>2000t$.
By Lemma~\ref{L10.2}, an active root with all sparse paths intact
owns twelve paths, one of each colour. An inactive root owns none.

A coloured vertex with no owner is \emph{exceptional}. For each $i$
take the dense paths contributing to $\Xi_i'$ and the sparse paths
$Q_p^{\Sigma_i}$ that are not intact. There are fewer than $36000t$
of the former and at most $|U|+2|Z'|$ of the latter. Indeed, at most
$|U|+|Z'|$ starting roots lie outside $\mathcal O$, and at most
$|Z'|$ other sparse paths in this system meet $Z'$.
Delete the first vertex of each of these paths and all vertices
in $Z'$. The remaining nonempty subpaths, called \emph{exceptional
segments}, partition the exceptional vertices of colour $i$.
Each vertex of $Z'$ belongs to at most one path in each of the two
systems for $i$. Hence the total number of segments over all colours is
less than $12(36000t+|U|+4|Z'|)<10^6t$.

Call a root $p\in\mathcal O$ \emph{usable} if none of the following
conditions holds, and denote the set of usable roots by $\mathcal A$.
\begin{enumerate}[label=\textnormal{(X\arabic*)},leftmargin=3em]
\item Some sparse path from $p$ is not intact.
\item A path from $p$ to $U$ uses at most four colours and has all
inner vertices in $X'$.
\item An approach from $p$ using at most five colours meets an
exceptional vertex.
\item An approach from $p$ using at most four colours meets
$W_{\mathrm{loss}}$.
\item For some $i\in\mathcal I$, an approach from $p$ in $G_{-i}$
meets a cycle of $G_{-i}-P'$.
\end{enumerate}

\begin{lemma}\label{L11.2}
We have $m-|\mathcal A|\le\eta$.
\end{lemma}

\begin{proof}
There are $|U\cup Z'|\le |U|+|Z'|$ roots outside $\mathcal O$.
At most $12|Z'|$ roots in $\mathcal O$ satisfy (X1), by disjointness
within each sparse system. Together these account for fewer than
$h$ roots by Lemma~\ref{L10.4}(a). Lemma~\ref{L11.1} bounds the
number satisfying (X2) by $2000h^3$.

For (X3), follow the approach to the exceptional vertex and continue
to the end of its exceptional segment. This adds no colour, so (O)
gives fewer than $12h$ possible roots per segment. For (X4), a fixed
vertex of $W_{\mathrm{loss}}\cap X'$ gives fewer than $12h$ roots
by (O), while a vertex of $W_{\mathrm{loss}}\cap P'$ can occur only
as the initial root itself. By (\ref{S4}), at most $12hd^{0.84}$ roots
satisfy (X4).

For each $i$, fewer than $10^6H$ strong components of $G_{-i}-P'$
contain a cycle by Proposition~\ref{P10.5}(c). Fix a vertex in each
such component. An approach witnessing (X5) can be continued within
the component to its fixed vertex, giving fewer than $h$ possible
roots per component by Proposition~\ref{P10.5}(a). Thus
Lemma~\ref{L5.1}(e) gives
\[
 m-|\mathcal A|\le h+2000h^3+12\cdot10^6ht
                  +12hd^{0.84}+12\cdot10^6Hh\le\eta .
 \qedhere
\]
\end{proof}

\subsection{The two-origin lemma}

For $p\in\mathcal A$ and $I\subseteq\mathcal I$, let $X_I(p)$ be
the set of $x\in X'$ reachable by an approach from $p$ in $G_I$.
An \emph{$I$-origin} of $x\in X'$ is any root $q\in\mathcal O$
with an approach to $x$ in $G_I$. Only the distinguished root $p$
has to be usable. An \emph{uncoloured step} is an arc with head
in $X^\circ$.

\begin{lemma}\label{L11.3}
Let $p\in\mathcal A$ and $I\subseteq\mathcal I$ with $|I|\le4$.
\begin{enumerate}[label=\textnormal{(\alph*)}]
\item $G[X_I(p)]$ is acyclic and $X_I(p)$ is closed under uncoloured
steps. From every $x\in X_I(p)$ such steps lead to a vertex with no
out-neighbour in $X^\circ$.
\item Suppose $x\in X_I(p)$ and $v$ has no out-neighbour in $X^\circ$.
Suppose also that $v$ is reachable from $x$ by zero or more uncoloured steps.
Then $v$ misses $U$ and every $I$-origin of $x$. It has at most two
out-neighbours in $X'$, each with an owner.
\item Each $x\in X_I(p)$ has at most two $I$-origins. If it has two,
say $p$ and $q$, then every $v$ as in \textnormal{(b)} satisfies
\[
 N_G^+(v)\cap P'=P'\setminus(U\cup\{p,q\}),
 \qquad |N_G^+(v)\cap X'|=2.
\]
\end{enumerate}
\end{lemma}

\begin{proof}
(a) Fix $i\in\mathcal I\setminus I$, so $G_I\subseteq G_{-i}$.
Any cycle in $G[X_I(p)]$ would witness (X5) for $p$. Appending an
uncoloured step to an approach in $G_I$ preserves reachability there.
Finiteness and acyclicity now give the last assertion.

(b) By (a), $v\in X_I(p)$. Fix an approach $A$ from $p$ to $v$
in $G_I$. An arc from $v$ to $U$ would give (X2). Every $I$-origin
$q$ of $x$ has an approach to $v$ in $G_I$ by continuing from $x$
along the given uncoloured steps. An arc $vq$ would close that
approach to a one-root cycle of $G_{-i}$ with $q\notin Z'$,
contrary to Proposition~\ref{P10.5}(b).

As $v$ has no out-neighbour in $X^\circ$, Lemma~\ref{L10.4}(b)
gives $a_v<H$ or $a_v\le2|Z'|$. In either case $a_v\le1000h$.
Each out-neighbour $y$ of $v$ in $X'$ is coloured and lies off
$A$ by (a). Appending $vy$ to $A$ uses at most five colours, so $y$
has an owner by the failure of (X3). In particular
$y\in\bigcup_j\Sigma_j$. Since $A$ uses at most four colours, the
failure of (X4) gives $v\notin W_{\mathrm{loss}}$. Thus $v$ has
at most two such out-neighbours.

(c) Let $\beta$ count the $I$-origins of $x$. They include $p$ and
are disjoint from $U$. Let $v$ be any vertex as in (b), which exists
by (a). Counting its
out-neighbours gives
\[
 d\le m-|U|-\beta+2\le d-\beta+2.
\]
Hence $\beta\le2$. If $\beta=2$, equality holds throughout, so both
the root bound and the exterior bound in (b) are attained.
\end{proof}

\section{Local improvements}\label{s12}

\subsection{Regions}

For $p\in\mathcal A$, a \emph{short approach} starts at $p$,
optionally follows a nonempty initial segment of one path owned by
$p$, and then takes zero or more uncoloured steps. In particular,
the trivial approach and approaches using only uncoloured steps
are allowed even when $p$ is inactive. The \emph{region} $\Omega_p$
is the set of exterior ends of short approaches from $p$. Since each
such approach uses at most one colour,
$\Omega_p\subseteq\bigcup_{i\in\mathcal I}X_{\{i\}}(p)$.

\begin{lemma}\label{L12.1}
Let $p\in\mathcal A$.
\begin{enumerate}[label=\textnormal{(\alph*)}]
\item Every uncoloured step from $\{p\}\cup\Omega_p$ ends in
$\Omega_p$. The coloured vertices of $\Omega_p$ are precisely those
owned by $p$.
\item Every vertex of $\{p\}\cup\Omega_p$ misses $p$, all vertices of
$U$ and all exceptional vertices.
\item Every vertex of $\{p\}\cup\Omega_p$ with no out-neighbour in
$X^\circ$ hits a vertex with an owner.
\end{enumerate}
\end{lemma}

\begin{proof}
Fix a short approach $A$ from $p$ to $v\in\{p\}\cup\Omega_p$, and
let $I$ be its set of colours.

(a) Appending an uncoloured step cannot revisit a vertex of $A$,
as that would create a cycle in $G[X_I(p)]$, contrary to
Lemma~\ref{L11.3}(a). The extended approach is still short.
The assertion about coloured vertices follows from the definition.

(b) An arc $vp$ would be a loop or would close $A$ to a one-root
cycle of some $G_{-i}$ with $p\notin Z'$, contrary to
Proposition~\ref{P10.5}(b). An arc to $U$ would give (X2).
An exceptional vertex cannot lie on $A$, so an arc to one would
extend $A$ to an approach witnessing (X3).

(c) By (b), $v$ hits at most $m-|U|-1\le d-1$ roots. Thus it hits
a vertex of $X'$, which must be coloured if no uncoloured step is
available. By (b) this vertex has an owner.
\end{proof}

Define a digraph $\Delta$ on $\mathcal O$. There is an arc $pq$ exactly
when $p\in\mathcal A$, $p\ne q$, and some vertex of $\{p\}\cup\Omega_p$
hits a vertex owned by $q$.

\begin{lemma}\label{L12.2}
The following hold.
\begin{enumerate}[label=\textnormal{(\alph*)}]
\item Every vertex of $\Delta$ has in-degree at most twelve.
\item If $p,q\in\mathcal A$ are distinct and $\Omega_p\cap\Omega_q\ne
\varnothing$, then $pq$ or $qp$ is an arc of $\Delta$.
\item At least $|\mathcal A|/13$ roots in $\mathcal O$ are active.
\end{enumerate}
\end{lemma}

\begin{proof}
(a) Fix a path $\Pi$ owned by $q$, with last vertex $e$. Suppose
two distinct roots $p_1,p_2\in\mathcal A\setminus\{q\}$ enter
$\Pi$ by a short approach followed by one arc. Continue each route
along $\Pi$ to $e$. Together with the approach from $q$ along
$\Pi$, the three routes use a set $I$ of at most three colours.
Thus $e\in X_I(p_1)$ has three $I$-origins, contrary to
Lemma~\ref{L11.3}(c). Each of the at most twelve paths owned by
$q$ therefore accounts for at most one incoming arc.

(b) Choose $x\in\Omega_p\cap\Omega_q$ and fix a short approach to $x$
from each of $p$ and $q$. Let $I$ consist of the colours of these two
approaches. We have
$|I|\le2$. Starting at $x$, take uncoloured steps until none is
possible. By Lemmas~\ref{L11.3} and~\ref{L12.1}(a), we end at a
vertex $v$ in both regions with two owned out-neighbours in $X'$.
If one of them, say $y$, had an owner outside $\{p,q\}$, adding the
colour of $y$ to $I$ would give three origins of $y$, contradicting
Lemma~\ref{L11.3}(c). An out-neighbour owned by $q$ gives $pq$,
and one owned by $p$ gives $qp$.

(c) From each $p\in\mathcal A$ take uncoloured steps as long as
possible. By Lemma~\ref{L11.3}(a) after the first step, this process
terminates. Lemma~\ref{L12.1} gives an out-neighbour with an active
owner $o(p)$ at the final vertex, even if we took no steps.
Either $o(p)=p$ or $p\,o(p)$ is an arc of $\Delta$. By (a), each
active root accounts for at most thirteen roots $p$.
\end{proof}

\subsection{Improvements}

A vertex $v$ is a \emph{suitable end} if $a_v\le2000t$. This includes
every last vertex of an owned path and every inactive root in
$\mathcal O$. By Lemma~\ref{L10.4} and $h\le t$ we have the
following bounds.
\begin{enumerate}[label=\textnormal{(T\arabic*)},leftmargin=3em]
\item Every suitable end misses fewer than $3000t$ roots.
\item Every other vertex has at least three out-neighbours in $X^\circ$.
\end{enumerate}

By (T1) and Lemma~\ref{L2.4}, a family of disjoint approaches to
suitable ends can be closed in pairs with few exceptions. When
counting $2\nu(G)$, we therefore assign one unit to each such
approach and two units to each cycle.

\begin{definition}\label{D12.3}
For $A\subseteq\mathcal A$ with $1\le|A|\le3$, an
\emph{improvement} of $A$ consists of $c\ge0$ cycles and $\ell\ge0$
approaches to suitable ends, all pairwise disjoint, such that all
their vertices lie in $A\cup\bigcup_{p\in A}\Omega_p$ and
$2c+\ell>|A|$.
\end{definition}

For $p\in\mathcal O$ and $j\ge0$ let $N^{(j)}(p)$ consist of the
vertices reachable from $p$ in $\Delta$ by paths of length at most
$j$, including $p$ itself.

\begin{lemma}\label{L12.4}
There is an active root $p_0\in\mathcal A$ such that
$N^{(3)}(p_0)\subseteq\mathcal A$ and no subset of $N^{(3)}(p_0)$
has an improvement.
\end{lemma}

\begin{proof}
Choose a maximal family $\mathcal K_0$ of pairwise disjoint subsets
of $\mathcal A$ admitting improvements. Join two members by an
undirected edge if an arc of $\Delta$ runs between them in either
direction. By Lemma~\ref{L12.2}(a), at most $3\cdot12=36$ arcs
enter any member. Thus every nonempty subfamily of $N$ members spans
at most $36N$ edges and contains a member of degree at most $72$.
Repeatedly selecting such a member and removing it and its neighbours
gives an independent subfamily $\mathcal K_1$ of size
$j_0\ge|\mathcal K_0|/73$.

Fix an improvement with $c_A$ cycles and $\ell_A$ approaches for
each $A\in\mathcal K_1$. Regions of roots in different selected
members are disjoint by Lemma~\ref{L12.2}(b), so these improvements
are disjoint. Let $\mathcal A_1$ consist of the usable roots outside
the selected members. For each $p\in\mathcal A_1$, take the approach
$A_p$ along any path owned by $p$ if active, and the trivial approach
otherwise. These approaches end at suitable ends. They are pairwise
disjoint and avoid the fixed improvements, since their exterior
vertices are owned by their respective roots and
Lemma~\ref{L12.1}(a) identifies the coloured vertices of each region.

Let $F$ be the set of initial roots of all these approaches, including
those of the fixed improvements. By (T1), the end of the approach
from $p\in F$ hits at least $|F|-3000t$ vertices of $F\setminus\{p\}$.
By Lemma~\ref{L2.4}(a),(b) we can close all but at most $6000t$
approaches in pairs. The resulting cycles avoid the fixed cycles.
Since $2c_A+\ell_A\ge|A|+1$, we obtain
\[
 d-1\ge2\nu(G)\ge
 \sum_{A\in\mathcal K_1}(2c_A+\ell_A)+|\mathcal A_1|-6000t
 \ge|\mathcal A|+j_0-6000t.
\]
By Lemmas~\ref{L11.2} and~\ref{L10.4}(a),
$|\mathcal A|\ge d-h/10-\eta$. Thus
$j_0\le\eta+h/10+6000t\le2\eta$ and $|\mathcal K_0|\le146\eta$.

The union $V_0$ of the members of $\mathcal K_0$ has size at most
$438\eta$ and meets every set admitting an improvement by maximality.
Put $V_1=V_0\cup(\mathcal O\setminus\mathcal A)$, so
$|V_1|\le439\eta$. Tracing arcs backwards from $V_1$ and using
Lemmas~\ref{L12.2}(a) and~\ref{L5.1}(e), we find that at most
\[
 439\eta(1+12+12^2+12^3)<d/100
\]
roots reach $V_1$ in at most three steps. By Lemma~\ref{L12.2}(c)
there are at least $|\mathcal A|/13>d/100$ active roots. Choose one
of them, $p_0$, for which $N^{(3)}(p_0)\cap V_1=\varnothing$. This gives
both assertions.
\end{proof}

\section{The final exchange}\label{s13}

Fix $p_0$ as in Lemma~\ref{L12.4} and write $N^{(j)}=N^{(j)}(p_0)$.
Then $N^{(0)}\subseteq N^{(1)}\subseteq N^{(2)}\subseteq
N^{(3)}\subseteq\mathcal A$, and no subset of $N^{(3)}$ admits an
improvement in the sense of Definition~\ref{D12.3}.
We first show that the twelve paths of an active root
in $N^{(1)}$ cannot all lead to a common vertex inside its region.
This will let us keep one path available when entering the region
from another root.

\begin{lemma}\label{L13.1}
The following hold.
\begin{enumerate}[label=\textnormal{(\alph*)}]
\item For every $b\in N^{(3)}$, the digraph $G[\Omega_b]$ is acyclic.
\item For distinct active roots $b,c\in N^{(3)}$, every closed walk
of positive length in $G[\Omega_b\cup\Omega_c]$ meets all twenty-four
paths owned by $b$ and $c$.
\end{enumerate}
\end{lemma}

\begin{proof}
A cycle in $G[\Omega_b]$ would improve $\{b\}$. For (b), if the
walk missed a path $\Pi$ owned by $b$, a cycle in the walk and the
approach consisting of $b$ followed by $\Pi$ would improve $\{b,c\}$,
since $2+1>2$. The same applies to a path owned by $c$.
\end{proof}

\begin{lemma}\label{L13.2}
Suppose $b\in N^{(2)}$ and a vertex of $\{b\}\cup\Omega_b$ hits a
vertex $z$ owned by $c\ne b$. Then $c\in N^{(3)}$ is active. There
is a path from $z$ to a vertex $v'$ hitting every root of
$\mathcal O\setminus\{b,c\}$, with all vertices after $z$ uncoloured
and in $\Omega_c$.
\end{lemma}

\begin{proof}
The arc $bc$ of $\Delta$ gives $c\in N^{(3)}$, and $c$ is active
because it owns a path. Take a short approach from $b$ to the tail
of the given arc and append the arc. Together with the approach from
$c$ to $z$ along its owned path this uses a set $I$ of at most two
colours. Hence $z\in X_I(b)$ has $I$-origins $b,c$. Take uncoloured
steps from $z$ until none is available. Lemma~\ref{L11.3}(a),(c)
gives a path ending at a vertex that hits every root outside
$U\cup\{b,c\}$. The path stays in $\Omega_c$ by
Lemma~\ref{L12.1}(a).
\end{proof}

The next lemma allows two paths to use different rules for extending
and stopping.

\begin{lemma}\label{L13.3}
Let $D$ be a finite acyclic digraph and let $x_1,x_2$ be distinct
vertices. For $\iota\in\{1,2\}$ fix a set $\mathcal E_\iota
\subseteq V(D)$ and, for each $v\notin\mathcal E_\iota$, a set
$N_\iota(v)$ of at least two out-neighbours of $v$.
There are disjoint paths $W_1,W_2$ such that $W_\iota$ starts at
$x_\iota$, ends in $\mathcal E_\iota$, and every other vertex $v$
on $W_\iota$ lies outside $\mathcal E_\iota$ and is followed by a
vertex of $N_\iota(v)$.
\end{lemma}

\begin{proof}
Fix a topological order of $D$. Start with the trivial paths at
$x_1,x_2$, declaring each path finished as soon as its end lies in
its prescribed set. At each step choose the unfinished path with
earliest end $v$ and extend it to a member of $N_\iota(v)$ different
from the other path's end.

Throughout, every vertex already left behind on either path precedes
every unfinished end. Indeed, this is true initially. The new end
follows $v$, and $v$ precedes the other end if the latter is
unfinished. Thus the assertion persists. In particular the new end
avoids all earlier vertices as well as the other end, so disjointness
is preserved. Finiteness forces both paths to finish.
\end{proof}

\begin{lemma}\label{L13.4}
If $b\in N^{(1)}$ is active, no vertex of $\Omega_b$ is reachable
in $G[\Omega_b]$ from every vertex owned by $b$.
\end{lemma}

\begin{proof}
Suppose there is such a vertex. Continue from it to a sink $u$ of
$G[\Omega_b]$, which exists by Lemma~\ref{L13.1}(a). Every vertex
owned by $b$ can reach $u$ inside $\Omega_b$. We shall construct
two disjoint paths $W$ and $Q$ as in Figure~\ref{fig:exchange}.
For a path $F$ we write $F[r,s]$ for the part from $r$ to $s$.

\emph{Step 1. Two choices at $v$.}
By Lemma~\ref{L12.1}, $u$ has no out-neighbour in $X^\circ$ and
hits a vertex $z$ with an owner $c$. Since $u$ is a sink in
$G[\Omega_b]$, we have $c\ne b$. Thus $bc$ is an arc of $\Delta$ and
$c\in N^{(2)}$ is active. Let $\Pi$ be the path owned by $c$
containing $z$ and let $e$ be its last vertex.

Take a short approach $A_0$ from $b$ to $u$, traverse $uz$, and
follow $\Pi[z,e]$. Then take uncoloured steps as long as possible.
From $z$ onwards we stay in $\Omega_c$ by Lemma~\ref{L12.1}(a),
so we stop at some $v$ by Lemma~\ref{L13.1}(a). The resulting walk
$W_0$ is a path. Indeed, a repetition would give a positive-length
closed walk in $G[\Omega_b\cup\Omega_c]$ meeting at most one path
owned by $c$, contrary to Lemma~\ref{L13.1}(b).

Let $I$ be the set of colours of $W_0$, so $|I|\le2$. The vertex
$e\in X_I(b)$ has $I$-origins $b,c$. By Lemma~\ref{L11.3}(b),(c),
$v$ has exactly two out-neighbours in $X'$, each with an owner.
Consider either neighbour $y'$. An owner outside $\{b,c\}$ would
give three origins of $y'$ after adding its colour to $I$,
contrary to Lemma~\ref{L11.3}(c). If $b$
owned $y'$, then $W_0[u,v]$, the arc $vy'$ and a path in $\Omega_b$
from $y'$ to $u$ would give a closed walk meeting only one path
owned by $c$, again contradicting Lemma~\ref{L13.1}(b).
Hence $c$ owns $y'$. It cannot lie on $\Pi$, as following $\Pi$
from $y'$ to $e$ and continuing to $v$ would then give a return
to $y'$ inside $\Omega_c$.

Fix a topological order $\prec$ of $G[\Omega_c]$ and name the two
neighbours $x\prec y$. Let $\Pi_x$ be the path owned by $c$
containing $x$, so $\Pi_x\ne\Pi$.

\emph{Step 2. Disjoint initial paths.}
Let $Q_0$ start at $c$ and follow $\Pi_x$ up to $x$, and put
$W_1=W_0\,vy$. Every vertex of $W_0$ in $\Omega_c$ precedes $x$.
This holds from $z$ onwards by the arc $vx$. If a vertex of $A_0$
lies in $\Omega_c$, it is uncoloured, since all coloured vertices
of $A_0$ are owned by $b$. The rest of $A_0$ then consists of
uncoloured steps and stays in $\Omega_c$ by Lemma~\ref{L12.1}(a).
This proves the assertion also before $z$.

In particular $y$ is new, so $W_1$ is a path. It avoids $Q_0$,
since $W_0$ avoids $c$ and $\Pi_x$, and $y$ follows $x$. This
argument also covers the possibility that $x$ and $y$ are on the
same owned path.

\begin{figure}[htbp]
\centering
\begin{tikzpicture}[
  x=1cm,y=1cm,>=Stealth,font=\small,
  point/.style={circle,fill=black,inner sep=1.65pt},
  root/.style={rectangle,draw=black,fill=white,inner sep=2.05pt},
  route/.style={->,line width=1.15pt},
  second/.style={->,line width=.75pt},
  helper/.style={->,densely dotted,line width=.75pt}]
\node[root,label=left:$b$] (b) at (0,0) {};
\node[point,label=above:$u$] (u) at (2.35,0) {};
\node[point,label=below:$z$] (z) at (3.65,-.84) {};
\node[point,label=above:$v$] (v) at (7.05,-.84) {};
\node[point,label=above:$y$] (y) at (8.9,0) {};
\node[point,label=right:$w$] (w) at (11.65,0) {};
\node[root,label=left:$c$] (c) at (0,-2.18) {};
\node[point,label=below:$x$] (x) at (8.9,-2.18) {};
\node[point,label=right:{\footnotesize suitable end}] (t) at (11.65,-2.18) {};
\draw[route] (b)--node[above] {$A_0$} (u);
\draw[route] (u)--(z);
\draw[route] (z)--node[below] {$W_0[z,v]$} (v);
\draw[route] (v)--(y);
\draw[route] (y)--node[above] {$W_2$} (w);
\draw[second] (c)--node[above] {$Q_0$} (x);
\draw[second] (x)--node[above] {$Q_1$} (t);
\draw[helper] (v)--(x);
\draw[->,dashed] (w) .. controls +(0,1.65) and +(0,1.65) ..
  node[above] {$wb$ if present} (b);
\end{tikzpicture}
\caption{The thick path $W$ and the lower path $Q$ in
Lemma~\ref{L13.4}. The dotted arc $vx$ belongs to neither path.
The dashed arc, when present, closes $W$. Otherwise the return
through $z'$ closes $W[u,w]$ at $u$ if $c'=b$, and closes $W$
at $b$ if $c'\ne b$. The segments $W_0[z,v]$, $W_2$ and $Q_1$
may be trivial.}
\label{fig:exchange}
\end{figure}
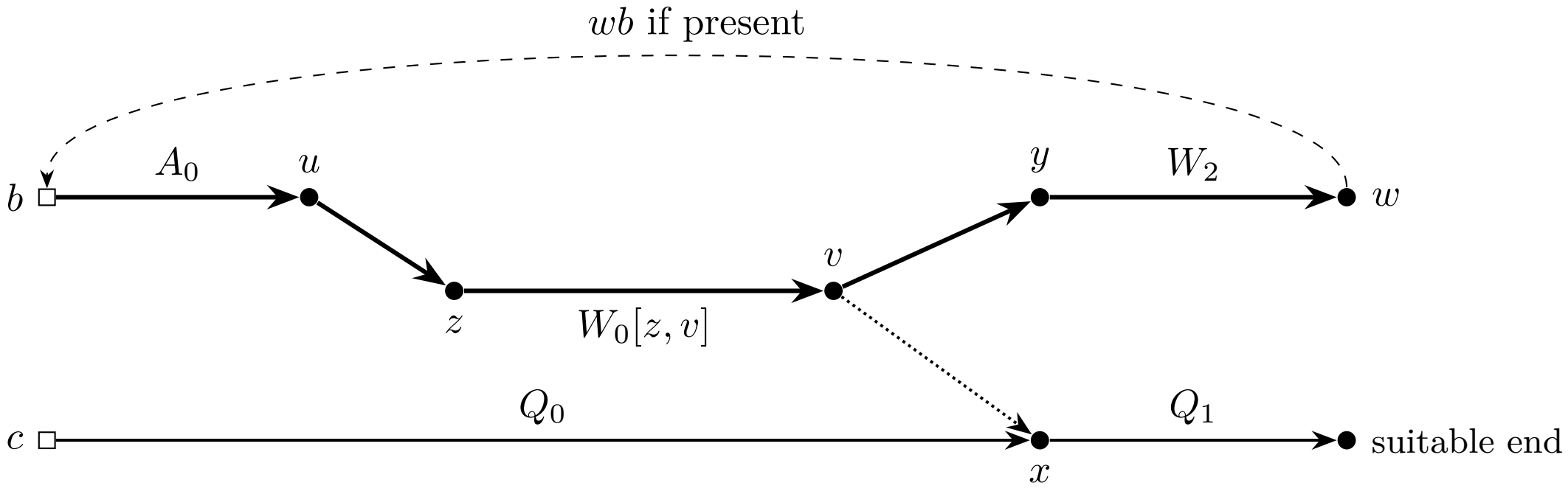

\emph{Step 3. Disjoint continuations.}
Apply Lemma~\ref{L13.3} in $G[\Omega_c]$ from $x$ and $y$.
For the first path let $\mathcal E_1$ be the suitable ends in
$\Omega_c$ and let $N_1(v')=N_G^+(v')\cap X^\circ$ outside
$\mathcal E_1$. These sets have at least three members, all in
$\Omega_c$, by (T2) and Lemma~\ref{L12.1}(a).

For the second path let $\mathcal E_2$ consist of the vertices of
$\Omega_c$ hitting $b$ or hitting a vertex with an owner other than
$c$. For $v'\in\Omega_c\setminus\mathcal E_2$, put
$N_2(v')=N_G^+(v')\cap X'$. The vertex $v'$ misses $b$ by definition,
and misses $c$, $U$ and all exceptional vertices by
Lemma~\ref{L12.1}(b). Thus it hits at most $m-|U|-2\le d-2$ roots.
Consequently $|N_2(v')|\ge2$. All members are uncoloured or owned
by $c$ and hence belong to $\Omega_c$.

Let $Q_1$ and $W_2$ be the two paths obtained. The former goes from
$x$ to a suitable end by uncoloured steps, and the latter goes from
$y$ to some $w\in\mathcal E_2$. Every vertex of these paths other
than $x$ follows $x$ in the order. By Step~2, none of those vertices
lies on $W_0$ or $Q_0$. Thus $Q=Q_0Q_1$ is a short approach from
$c$ to a suitable end, and $W=W_1W_2$ is a path from $b$ to $w$
disjoint from $Q$.

\emph{Step 4. Closing a walk disjoint from $Q$.}
If $w$ hits $b$, the cycle obtained by closing $W$ and the approach
$Q$ improve $\{b,c\}$. Otherwise $w$ hits a vertex $z'$ owned by
some $c'\ne c$. We choose a return path $P_{\mathrm{ret}}$ starting
at $z'$ as follows.
\begin{itemize}
\item If $c'=b$, take a path from $z'$ to $u$ in $G[\Omega_b]$,
using the defining property of $u$.
\item If $c'\ne b$, apply Lemma~\ref{L13.2} to the arc $wz'$ with
$c\in N^{(2)}$ in place of $b$. Then $c'\in N^{(3)}$ is active.
Take the resulting path from $z'$ to a vertex $v'$ hitting $b$.
All vertices after $z'$ are uncoloured and lie in $\Omega_{c'}$.
\end{itemize}

We claim that $P_{\mathrm{ret}}$ avoids $Q$. A common vertex $s$
would lie on the uncoloured part of $Q_1$ after $x$, since no
vertex of $P_{\mathrm{ret}}$ is owned by $c$ and the path avoids
all roots. Consider the route from $u$ along $W_0[u,v]$, the arc
$vx$ and $Q[x,s]$. If $c'=b$, continuing along
$P_{\mathrm{ret}}[s,u]$ gives a closed walk in
$G[\Omega_b\cup\Omega_c]$ meeting at most two paths owned by $c$,
namely $\Pi$ and $\Pi_x$. This contradicts Lemma~\ref{L13.1}(b).

If $c'\ne b$, we use the arc $vx$ in place of the route through $y$.
This avoids having to count any of the colours encountered along $W_2$.
Add the colours of $x$ and $z'$ to $I$ to obtain $I''$, with $|I''|\le4$. The vertex $s$ has three $I''$-origins.
From $b$ follow $W_0$ to $v$, then $vx$ and $Q[x,s]$. From $c$
follow $Q$ to $s$. From $c'$ follow its owned path to $z'$ and
then $P_{\mathrm{ret}}[z',s]$. This contradicts
Lemma~\ref{L11.3}(c), proving the claim.

For $c'=b$, append $wz'$ and $P_{\mathrm{ret}}$ to $W[u,w]$.
The resulting closed walk contains a cycle disjoint from $Q$, so
we have an improvement of $\{b,c\}$. For $c'\ne b$, append $wz'$,
$P_{\mathrm{ret}}$ and $v'b$ to $W$. Again we have a closed walk
disjoint from $Q$, and we take a cycle $C$ in it. The walk may
repeat vertices, but it avoids $c'$ and its only vertex owned by
$c'$ is $z'$. Choose a path $\Pi'$ owned by $c'$ avoiding $z'$.
Then $C$, $Q$ and the approach from $c'$ along $\Pi'$ are pairwise
disjoint and lie in $\{b,c,c'\}\cup\Omega_b\cup\Omega_c\cup
\Omega_{c'}$. Since $2+2>3$, they improve $\{b,c,c'\}\subseteq
N^{(3)}$. Both cases contradict Lemma~\ref{L12.4}.
\end{proof}

\subsection{Two regions}

Put $p=p_0$. The region $\Omega_p$ is nonempty since $p$ owns
twelve paths. Choose a sink $u_0$ of $G[\Omega_p]$ using
Lemma~\ref{L13.1}(a). By Lemma~\ref{L12.1}, $u_0$ hits a vertex
$y_1$ owned by some $q\ne p$. Thus $q\in N^{(1)}$ is active.
Put $\Omega=\Omega_p\cup\Omega_q$ and for $b\in\{p,q\}$ write
$\bar b$ for the other root.

A \emph{$b$-walk} consists of blocks $B_1,\ldots,B_j$, $j\ge1$,
joined by arcs, subject to the following rules.
\begin{enumerate}[label=\textnormal{(W\arabic*)},leftmargin=3.2em]
\item Each block $B_i$ consists of a nonempty subpath of a path
$\Pi_i$ owned by $b$, followed by zero or more uncoloured steps.
For $i<j$, the subpath ends at the last vertex of $\Pi_i$.
\item The first vertex of $B_1$ is hit by a vertex of $\Omega_{\bar b}$.
For $i\ge2$, the last vertex of $B_{i-1}$ hits the first vertex of
$B_i$.
\end{enumerate}
The walk is \emph{complete} if the owned subpath in $B_j$ also ends
at the last vertex of $\Pi_j$. Let $\Omega_b^*$ consist of all last
vertices of $b$-walks. Every nonempty initial part of a $b$-walk is
a $b$-walk, so all its vertices lie in $\Omega_b^*$.

\begin{lemma}\label{L13.5}
Let $b\in\{p,q\}$.
\begin{enumerate}[label=\textnormal{(\alph*)}]
\item We have $\Omega_b^*\subseteq\Omega_b$, and $\Omega_b^*$ is
closed under uncoloured steps. For each coloured vertex in
$\Omega_b^*$, the entire suffix from it on its owned path lies in
$\Omega_b^*$.
\item Every $b$-walk avoids at least one path owned by $b$.
\item Every vertex of $\Omega_b^*$ has at least two out-neighbours
in $X'$, and all its out-neighbours in $X'$ belong to $\Omega$.
\end{enumerate}
\end{lemma}

\begin{proof}
(a) Each block stays in $\Omega_b$ by Lemma~\ref{L12.1}(a).
We may append an uncoloured step to the last block. If the last
vertex is coloured, we may instead extend the owned subpath along
the rest of its path.

(b) Suppose a $b$-walk meets all twelve paths owned by $b$. Each
of these paths must be some $\Pi_i$ in (W1). Let $e$ be the last
vertex of $\Pi_j$. Every vertex on $\Pi_j$ can reach $e$ along
$\Pi_j$. From a vertex of any other $\Pi_i$, follow that path to
its last vertex, which lies on $B_i$ by (W1). Follow the walk to
the start of $B_j$ and then $\Pi_j$ to $e$. Thus every vertex owned
by $b$ can reach $e$ in $G[\Omega_b]$, contrary to Lemma~\ref{L13.4}.

(c) Let $W$ be a $b$-walk ending at $v$. By (W2) we may prepend a
short approach from $\bar b$ to a vertex of $\Omega_{\bar b}$ and
the arc from that vertex to the start of $W$. The resulting walk
$W^+$ from $\bar b$ to $v$ avoids some path $\Pi$ owned by $b$,
since $W$ avoids it by (b) and all coloured vertices of the prepended
approach are owned by $\bar b$.

If $v$ hit $\bar b$, closing $W^+$ would give a closed walk of
positive length disjoint from the approach from $b$ along $\Pi$.
A cycle in that walk and this approach would improve $\{p,q\}$. If $v$
hit a vertex $z$ owned by $c\notin\{p,q\}$, then $c\in N^{(2)}$
since $b\in N^{(1)}$. By Lemma~\ref{L13.2} we could continue from
$z$ by uncoloured steps in $\Omega_c$ and then return to $\bar b$.
This closed walk avoids $\Pi$, $b$ and $c$, and its only vertex
owned by $c$ is $z$. Take a cycle in the walk, the approach from
$b$ along $\Pi$, and an approach from $c$ along any of its paths
avoiding $z$. These would improve $\{p,q,c\}$, again impossible.

By Lemma~\ref{L12.1}(b), $v$ also misses $b$, $U$ and every
exceptional vertex. Thus $v$ hits at most $m-|U|-2\le d-2$ roots
and at least two vertices of $X'$. Every exterior out-neighbour
is uncoloured or owned by $p$ or $q$, and hence lies in $\Omega$
by Lemma~\ref{L12.1}(a).
\end{proof}

\begin{lemma}\label{L13.6}
Every vertex of $\Omega$ has at least two out-neighbours in $\Omega$.
Every $v\in\Omega$ with exactly two out-neighbours there is a suitable end.
\end{lemma}

\begin{proof}
We first find a cycle $C_0$ in $G[\Omega_p^*\cup\Omega_q^*]$.
The suffix of the path owned by $q$ starting at $y_1$ is a complete
$q$-walk. Suppose the current walk ends with a complete $b$-walk
whose last vertex is $v$. By Lemma~\ref{L13.5}(c), choose an
out-neighbour $v'\in\Omega$. If $v'$ is uncoloured, append it to
the last block. If $v'$ is owned by $b$, append the whole suffix of
its path starting at $v'$ as a new block. In either case we still
have a complete $b$-walk as a suffix. If $v'$ is owned by $\bar b$,
append the corresponding suffix of its path. This suffix is itself
a complete $\bar b$-walk since $v\in\Omega_b$. Each operation adds
at least one step, and every added vertex lies in
$\Omega_p^*\cup\Omega_q^*$. We thus obtain arbitrarily long walks
in this finite subdigraph, which yields $C_0$.

Now let $e\in\Omega$ be a suitable end. Choose $b$ with $e\in\Omega_b$
and a short approach $A$ from $b$ to $e$. The approach must meet
$C_0$, since otherwise they would improve $\{p,q\}$. At a common
vertex $y$, if $y$ is uncoloured then only uncoloured steps remain
on $A$. If $y$ is coloured then it is owned by $b$ and belongs to
$\Omega_b^*$, since the other region contains no vertex owned by
$b$. From $y$ the approach follows part of that owned path and then
takes uncoloured steps. In either case Lemma~\ref{L13.5}(a) gives
$e\in\Omega_p^*\cup\Omega_q^*$.

Thus every suitable end in $\Omega$ has at least two out-neighbours
in $\Omega$ by Lemma~\ref{L13.5}(c). Every other vertex of $\Omega$
has at least three there by (T2) and Lemma~\ref{L12.1}(a).
\end{proof}

\subsection{Proof of Theorem~\ref{Th1.2}}

Let $f_1,f_2,f_3$ be the first vertices of three distinct paths
owned by $p$. They are distinct vertices of $\Omega$ hit by $p$.
Form $G^+$ from $G[\Omega]$ by adding a new vertex $w^+$, the arcs
$w^+f_\iota$ for $\iota=1,2,3$, and an arc $vw^+$ from each vertex
$v$ of out-degree two in $G[\Omega]$. Lemma~\ref{L13.6} gives
$\delta^+(G^+)\ge3$. By Lemma~\ref{L2.6}, $G^+$ contains two
disjoint cycles $C'$ and $C''$.

If both cycles avoid $w^+$, they improve $\{p,q\}$. Otherwise
assume $w^+\in V(C')$. Its successor on $C'$ is some $f_\iota$,
and its predecessor $e$ is a suitable end by Lemma~\ref{L13.6}.
Deleting $w^+$ leaves a path in $G[\Omega]$ from $f_\iota$ to $e$,
possibly trivial if $C'$ has length two. Prepending the arc
$pf_\iota$ gives an approach from $p$ to a suitable end disjoint
from $C''$. Together they improve $\{p,q\}$ since $2+1>2$.

Both cases contradict Lemma~\ref{L12.4}, as $\{p,q\}\subseteq N^{(3)}$.
Hence the counterexample $G$ of Section~\ref{s5} cannot exist.
This proves Theorem~\ref{Th1.2}.\hfill$\square$

\section{Concluding remarks}\label{s14}

The threshold $k\ge 10^{9000}$ in Theorem~\ref{Th1.2} comes from the choice
of parameters in Section~\ref{s5}. We have made no attempt to optimise it.
In particular, we use the size of $k$ to ensure that the number $\eta$ of
roots we may lose is small compared with $d$. Once Lemmas~\ref{L11.3}
and~\ref{L12.4} are available, the exchange in Section~\ref{s13} involves
no asymptotic estimates. It would be interesting to find an argument that
covers all values of $k$.

Proposition~\ref{P6.5} yields $\delta^+(D)\le 2\nu(D)+O(\log^3 d)$ for
every nonempty digraph $D$ on at most $d^3$ vertices. Its proof uses the
fractional bound of Theorem~\ref{Th3.1}, the quantitative price inequality
of Lemma~\ref{L4.1} and the potential of Section~\ref{s6}. In particular,
this part of the argument is independent of the choice of a minimum
counterexample.

Let $\kappa^*$ be the largest constant for which
$|z|-r\ge\kappa^*\Lambda_z$ holds under the hypotheses of
Lemma~\ref{L4.1}. We have $1/2000\le\kappa^*\le1/2$. For the upper bound,
take a directed cycle of length $g\ge3$, put $r=1$ and assign price $2/g$
to every vertex. These prices are feasible and
\[
 \frac{|z|-r}{\Lambda_z}=\frac{1}{2-4/g}\longrightarrow\frac12
 \qquad\text{as }g\longrightarrow\infty.
\]
It would be interesting to determine $\kappa^*$.

\section*{Declaration on the use of AI tools}
AI tools were used to assist in discussing proof strategies, checking proofs, and polishing the exposition of this paper. The authors have carefully reviewed all outputs from these tools and take full responsibility for the mathematical content of the manuscript.

\appendix
\section{Verification of the parameter inequalities}\label{app}

We use only that $d\ge10^{9000}$ is an integer and $n=d^3$.

\begin{proof}[Proof of Lemma~\ref{L5.1}]
\textup{(a)} We have $L=10\log(2d)>10\cdot9000\log 10>10^4$.
Also $(n+1)^2\le (2d)^6\le (2d)^{10}=e^L$ and
$\log n=3\log d\le0.3L$.

For the remaining parts we first observe that $L\le d^{0.0007}$.
Indeed, at $d=10^{9000}$ we have $L<2.1\cdot10^5$ and
$d^{0.0007}=10^{6.3}>1.9\cdot10^6$. The function
$d^{0.0007}/\log(2d)$ is increasing throughout this range since
$0.0007\log(2d)>1$. We also have $10^x\le d^{x/9000}$ for $x\ge0$.

\smallskip\noindent
\textup{(b)} Using $B=8\cdot10^{36}L^3$ and $\lceil x\rceil\le2x$ for $x\ge1$ gives
\[
\begin{aligned}
 10^{70}BL&=8\cdot10^{106}L^4\le10^{110}L^5\le R,\\
 10^{26}R^2L&\le4\cdot10^{246}L^{11}\le10^{255}L^{12}\le H,\\
 10^{20}H^2L&\le4\cdot10^{530}L^{25}\le10^{540}L^{26}\le h .
\end{aligned}
\]
For upper bounds, substitute $L\le d^{0.0007}$ into the definitions to obtain
\[
 R\le2\cdot10^{110}d^{0.0035}\le d^{0.016},\quad
 H\le2\cdot10^{255}d^{0.0084}\le d^{0.037},\quad
 h\le2\cdot10^{540}d^{0.0182}\le d^{0.079}.
\]
Consequently $h<d^{4/5}\le t\le2Hd^{4/5}\le d^{0.838}$.
Clearly $\rho=d^{-4/5}\le1/512$.

\smallskip\noindent
\textup{(c)} Part (b) gives $10^{24}R^2\le10^{24}d^{0.032}<d$, and
$10^{14}B/R\le 8\cdot10^{50}L^3/(10^{110}L^5)<10^{-50}$.

\smallskip\noindent
\textup{(d)} Since $4\cdot12000^3<10^{13}$ and $h^3\le d^{0.237}$, we have
$4(12000h)^3d^{3/5}<10^{13}d^{0.837}\le d^{0.84}$.

\smallskip\noindent
\textup{(e)} By (b) we have $tHh\le d^{0.954}$, $hd^{0.84}\le d^{0.919}$
and $h^3\le d^{0.237}$. Hence
\[
 10^{15}tHh+100hd^{0.84}+10^5h^3
 \le 2\cdot10^{15}d^{0.954}\le d^{0.96}=\eta,
\]
where the last inequality uses $d^{0.006}\ge10^{54}$. Finally,
$10^6\cdot12^3<10^{10}\le d^{0.04}$, so $10^6\cdot12^3\eta\le d$.
\end{proof}

\end{document}